\pdfoutput=1
\documentclass[11pt,a4paper]{article}
\usepackage[T1]{fontenc}
\usepackage[utf8]{inputenc}
\usepackage{lmodern}
\usepackage[margin=1.13in]{geometry}
\usepackage{amsmath,amssymb,amsthm,mathtools}
\usepackage{enumitem}
\usepackage[hidelinks]{hyperref}
\usepackage{xurl}
\usepackage[expansion=false]{microtype}
\newtheorem{theorem}{Theorem}[section]

\newtheorem{proposition}[theorem]{Proposition}
\newtheorem{corollary}[theorem]{Corollary}
\theoremstyle{definition}\newtheorem{definition}[theorem]{Definition}
\newtheorem{example}[theorem]{Example}
\theoremstyle{remark}\newtheorem{remark}[theorem]{Remark}
\newcommand{\E}{\mathbb E}\newcommand{\T}{\mathbb T}\newcommand{\R}{\mathbb R}
\newcommand{\J}{\operatorname{Proj}_2}\newcommand{\Proj}{\operatorname{Proj}}
\newcommand{\LKC}{\mathcal L}\newcommand{\Vol}{\operatorname{Vol}}
\newcommand{\Var}{\operatorname{Var}}\newcommand{\tr}{\operatorname{tr}}
\newcommand{\flag}[2]{\genfrac{[}{]}{0pt}{}{#1}{#2}}
\hypersetup{pdftitle={Second-Order Gaussian Kinematic Formulas for Random Eigenfunctions},pdfauthor={Domenico Marinucci, Michele Stecconi}}

\title{Second-Order Gaussian Kinematic Formulas\\ for Random Eigenfunctions}
\author{Domenico Marinucci\\
{\small Department of Mathematics, University of Rome Tor Vergata}\\
{\small 00133 Rome, Italy}\\
{\small\texttt{marinucc@mat.uniroma2.it}}\\[2ex]
Michele Stecconi\\
{\small Department of Mathematics (DMATH), University of Luxembourg}\\
{\small 6 avenue de la Fonte, L-4364 Esch-sur-Alzette, Luxembourg}\\
{\small\texttt{michele.stecconi@uni.lu}}}
\date{}
\begin{document}\maketitle

\begin{abstract}
One of the major developments in random geometry over the last two decades has been the Gaussian kinematic formula of Adler and Taylor, which provides a remarkably elegant expression for the expected values of a broad class of geometric functionals, namely the Lipschitz--Killing curvatures (LKCs) of excursion sets of Gaussian random fields on manifolds.
This paper gives a second-order counterpart of this formula.
More precisely, we
derive an exact, non-asymptotic expression for the projection of geometric functionals
onto the second Wiener chaos, showing that this projection can be recovered directly
from their expected values, provided that the functional is invariant under an irreducible action on the space of Gaussian coefficients of the field. For arithmetic random waves we use a separate argument. In many circumstances, the second chaos also provides the
leading term in the high-frequency limit, in which case our formula immediately yields
the leading-order behaviour of the variance.

Our results provide a unified approach to a number of special cases investigated in
the literature over the last decade. The formula applies to all LKCs of the excursion sets, including volume, boundary measure and Euler--Poincar\'e characteristic, and to critical point counts. Perhaps more surprisingly, the same principle applies
beyond the framework of the classical Gaussian kinematic formula, encompassing
non-local topological functionals such as Betti numbers. We illustrate our results in a variety of geometric settings, including spheres, projective
spaces, product manifolds and tori.

\end{abstract}
\medskip
\noindent\textbf{Keywords and Phrases:} Gaussian kinematic formula; random eigenfunctions; homogeneous manifolds; Lipschitz--Killing curvatures; Wiener chaos; excursion sets; Berry cancellation.

\smallskip
\noindent\textbf{2020 Mathematics Subject Classification:} Primary 60G60; Secondary 60G15, 60D05, 58J50.
\tableofcontents

\section{Introduction}

Let $f$ be a Gaussian random function on a compact manifold $M$, and let $F(f)$ be a geometric quantity computed from $f$: the volume of the region $\{f\ge u\}$, the size of its boundary, its Euler--Poincar\'e characteristic, the number of its connected components. The mean $\E F(f)$ is often known in closed form; for the Lipschitz--Killing curvatures of excursion sets it is given by the Gaussian kinematic formula of Adler and Taylor. This paper asks what can be said about the fluctuation $F(f)-\E F(f)$.

A functional of a Gaussian vector has an orthogonal expansion $F=\sum_{q\ge0}\Proj_qF$ into Wiener chaoses: $\Proj_0F=\E F$ is the mean, $\Proj_1F$ is linear in the Gaussian coefficients, $\Proj_2F$ is quadratic, and so on. We show that, when the law of $f$ is invariant under a group of isometries of $M$ that acts irreducibly on the space of coefficients (random spherical harmonics are the main example), the first chaos vanishes and the second one is
\begin{equation}\label{eq:master}
 \J F_u(f)
 =-\frac{u}{2\Vol(M)}\left\{\frac{d}{du}\E F_u(f)\right\}
 \int_M\big(f(x)^2-1\big)\,dV(x).
\end{equation}
Here $f$ has unit variance and $F_u$ is any square-integrable functional of the excursion set $\{f\ge u\}$ that is invariant under the group. Thus the first non-trivial term of the expansion is known as soon as the mean is known as a function of the level, and its random part is always the same variable, the centred squared $L^2$-norm of $f$. The identity holds for each fixed eigenspace; no high-frequency limit is involved.

\paragraph{Main results.} The paper contains the following results.
\begin{enumerate}[leftmargin=*,label=(\roman*)]
\item \emph{The general identity.} Theorem~\ref{thm:overview} proves~\eqref{eq:master}, and the vanishing of the first chaos, in the setting just described. It is stated for families $(F_u)$ of invariant functionals that scale like functionals of the excursion set $\{f\ge u\}$; since every invariant functional belongs to such a family, it gives the second chaos of every square-integrable invariant functional of $f$. The functional need be neither local nor smooth: on spheres, the theorem applies to the number of connected components, to the Betti numbers and to the number of critical points of the excursion sets (Corollary~\ref{cor:betti-critical}).
\item \emph{Two-point homogeneous spaces.} On a compact two-point homogeneous space the geometry forces every eigenspace of the Laplacian to be irreducible under the isometries, and the classical GKF~\eqref{eq:intro-gkf} gives the mean of the LKCs of the excursion sets. Applying Theorem~\ref{thm:overview} to random eigenfunctions and to these functionals, we obtain a second-order GKF on these spaces (Corollary~\ref{cor:two-point}): an explicit formula for the second chaos of every LKC of the excursion sets. Examples are the spheres, the projective spaces over the real and the complex numbers and over the quaternions, and the projective plane over the octonions,\footnote{There is no octonionic projective space of dimension $m\ge3$: a projective space of dimension at least three satisfies Desargues' theorem, and is therefore coordinatized by an associative division ring, whereas the octonions are not associative. The octonionic projective line is the sphere $\mathbb S^8$, and the octonionic projective plane $\mathbb{OP}^2=F_4/\mathrm{Spin}(9)$, of dimension $16$, is a non-Desarguesian plane, constructed from the exceptional Jordan algebra of $3\times3$ Hermitian octonionic matrices; see \cite[Section~3]{Baez02}.} with their standard metrics; by a theorem of Wang \cite{Wang52}, every compact connected two-point homogeneous space of dimension at least two is homeomorphic to one of them.
\item \emph{Spheres.} On $\mathbb S^d$ we write the second-order GKF explicitly (Corollary~\ref{cor:sphere}), and in dimensions two, three and four we spell it out for every LKC (Section~\ref{subsec:explicit}).
\item \emph{Arithmetic random waves.} We extend the list of spaces on which~\eqref{eq:master} holds for the LKCs of random eigenfunctions to the standard flat tori $\T^d=\R^d/\mathbb Z^d$, in every dimension, that is, to arithmetic random waves (Theorem~\ref{thm:torus}; the explicit formula is Corollary~\ref{cor:torus}, and for $d=2$ it gives the projections computed in \cite{CMR}, see Remark~\ref{rem:CMR}). Theorem~\ref{thm:overview} does not apply here, because the isometries of the torus do not, in general, act irreducibly on its eigenspaces, and the proof is independent and ad hoc, via a perturbation argument.\end{enumerate}
In particular, the second-order GKF~\eqref{eq:master} holds for every LKC of the excursion sets of random eigenfunctions on spheres $\mathbb S^d$ and on the projective spaces $\mathbb{RP}^d$, $\mathbb{CP}^m$, $\mathbb{HP}^m$ and $\mathbb{OP}^2$, where it takes the form~\eqref{eq:two-point-gkf}, and on standard flat tori $\R^{d}/\mathbb{Z}^{d}$, where it takes the form of Corollary~\ref{cor:torus}.

\paragraph{Idea of the proof.} The reason for~\eqref{eq:master} is short. By Schur's lemma, an invariant quadratic form on an irreducible representation is a multiple of the squared norm, so $\J F$ is a multiple of $\|X\|^2-N$, where $X\in\R^N$ is the vector of coefficients. Irreducibility is the key point: it makes the invariant part of the second chaos one-dimensional, spanned by $\|X\|^2-N$, so that a single number determines the second chaos of an invariant functional. The multiple is the covariance of $F$ with $\|X\|^2-N$, which is twice the derivative of $\E F$ with respect to the variance of $X$; and multiplying $f$ by a constant has the same effect on $\{f\ge u\}$ as dividing $u$ by that constant. The higher chaoses do not have this property, and this already explains why it is hard to go beyond the second: their invariant part is in general not spanned by functions of $\|X\|$, which is all that a change of the variance can detect. For spherical harmonics of even degree, for instance, the third chaos of the excursion area is in general a non-zero multiple of $\int_M H_3(f)$ \cite{MW11}, while no function of $\|X\|$ has a non-zero third chaos. The symmetry step is the argument by which \cite{GMPPS} prove that the second chaos of \emph{scale-invariant} functionals, such as the nodal volume, vanishes (see Section~\ref{subsec:relation}); the derivative step is an elementary identity from classical mathematical statistics, relating the derivative of an expectation with respect to a parameter to the covariance with the corresponding score function. In our setting, the Gaussian variance score belongs to the second Wiener chaos. Combined with the underlying representation-theoretic symmetry, this elementary observation allows us to bypass entirely the often lengthy computations of Hermite coefficients and to recover the second-chaos projection directly from the expected value of the geometric functional.

The rest of this introduction recalls the background: the Gaussian kinematic formula (Section~\ref{subsec:gkf}), the nodal problem and the random wave models (Section~\ref{subsec:nodal}), and the use of Wiener chaos in this area (Sections~\ref{subsec:chaos-lit} and~\ref{subsec:higher}). Section~\ref{subsec:unifying} places our results in this literature, and Section~\ref{subsec:structure} describes the structure of the paper.

\subsection{Gaussian geometry and the classical kinematic formula}\label{subsec:gkf}
The geometry of excursion sets of Gaussian random fields lies at the intersection of probability, differential geometry, and integral geometry. Let $f$ be a centred, unit-variance Gaussian field on a compact $d$-dimensional Riemannian manifold $(M,g)$. Its excursion set at level $u\in\R$ is
\[
 A_u(f)=\{x\in M:f(x)\ge u\}.
\]
If $f$ is smooth, then almost surely $u$ is a regular value of $f$, see \cite[Lemma~3.8]{PS26}.\footnote{This was first proved in \cite[Theorem~7]{LS-DiffTop}; see also \cite[Theorem~3.2]{KacRiceTransverse}, \cite[Proposition~4.10]{MathisStecconi}, \cite[Proposition~4.5]{NodalDiff}.} In that case $A_u(f)$ is a compact $d$-dimensional submanifold of $M$ with smooth boundary $\{f=u\}$, and the curvature quantities below are well defined.
The geometric quantities associated with $A_u(f)$ include its volume, boundary measure, integrated curvature functionals and Euler--Poincar\'e characteristic. A unified language is supplied by the Lipschitz--Killing curvatures (LKCs) $\LKC_k$, $0\le k\le d$: for example $\LKC_d$ is volume, $\LKC_{d-1}$ is one half of boundary hypersurface measure, and $\LKC_0$ is Euler--Poincar\'e characteristic. Their expectations, fluctuations, and joint distributions encode different aspects of the geometry of random excursions. These are by no means the only geometric quantities of interest: the number of connected components, the Betti numbers or the number of critical points are equally natural. The Lipschitz--Killing curvatures are special in one respect: they are additive, that is, $\LKC_k(A\cup B)=\LKC_k(A)+\LKC_k(B)-\LKC_k(A\cap B)$, and are given by integrals of local curvature; by Hadwiger's theorem they span all continuous, rigid-motion-invariant additive functionals on convex bodies \cite{Hadwiger57,KlainRota97}. This is what makes their means computable in closed form, through tube formulas, and what makes them useful in statistics: at high levels the expected Euler--Poincar\'e characteristic of $A_u(f)$ approximates the probability that the maximum of $f$ exceeds $u$, with an exponentially small error \cite{TTA05}. This approximation is the basis of significance tests for peaks of random fields in neuroimaging and astrophysics \cite{Worsley95,Worsley96}.

The foundational programme of Adler and Taylor, culminating in the monograph \emph{Random Fields and Geometry} \cite{AT}, put these questions into a systematic geometric framework. The Gaussian kinematic formula (GKF) relates the expected LKCs of Gaussian excursion sets to the intrinsic geometry of the parameter manifold and to Gaussian Minkowski functionals of the target set. Taylor's original Gaussian kinematic formula \cite{Taylor06} and the subsequent work of Taylor and Adler \cite{TA09} established and developed this connection between Gaussian probability and classical tube and kinematic formulae. A particularly important feature is that the geometry relevant to the GKF is measured through the metric induced by the field,
\[
 g^f_x(v,w)=\E\{(vf)(x)(wf)(x)\},\qquad v,w\in T_xM,
\]
under the usual nondegeneracy assumptions. This metric need not coincide with the metric $g$ in which one wishes to measure the LKCs. Keeping the two metrics distinct is essential in anisotropic examples and on product spaces (Examples~\ref{ex:products}, \ref{ex:spin} and~\ref{ex:rect-torus}).

When the induced metric is a constant multiple of the given one, $g^f=cg$ (such fields are called \emph{homothetic} in \cite{ST25}), the GKF takes the familiar form
\begin{equation}\label{eq:intro-gkf}
 \E\LKC_k^g(A_u(f))
 =\sum_{j=0}^{d-k}\flag{k+j}{j}
 \LKC_{k+j}(M,g)\,c^{j/2}\rho_j(u),
\end{equation}
where $\rho_0(u)=1-\Phi(u)$ and $\rho_j(u)=(2\pi)^{-(j+1)/2}H_{j-1}(u)e^{-u^2/2}$ for $j\ge1$, with $H_j$ the Hermite polynomials ($H_0=1$, $H_1(u)=u$, $H_2(u)=u^2-1$, \dots), and where the flag coefficients are
\[
\flag{n}{j}=\binom nj\frac{\omega_n}{\omega_j\,\omega_{n-j}},\qquad \omega_n=\frac{\pi^{n/2}}{\Gamma(n/2+1)}
\]
the volume of the unit ball of $\R^n$. The formula describes the \emph{mean} of the random geometric functional, but by itself does not describe its fluctuations. When $g^f$ is not proportional to $g$, the expected LKCs in the metric $g$ are not given by \eqref{eq:intro-gkf}; in dimension three they have been computed in \cite{PS26}, see Section~\ref{subsec:chaos-lit}.

\subsection{Nodal geometry, Yau's conjecture, and random wave models}\label{subsec:nodal}
A particularly influential motivation for studying the geometry of Laplace eigenfunctions comes from the structure and size of their zero sets. The nodal set is where the eigenfunction changes sign, and its size measures how much the eigenfunction oscillates. An eigenfunction with eigenvalue $\lambda$ varies on the scale of the wavelength $\lambda^{-1/2}$, so one expects its nodal set to be a hypersurface spread through $M$ at mutual distance of order $\lambda^{-1/2}$, with $(d-1)$-volume of order $\sqrt\lambda$. Nodal sets and nodal domains (Courant's theorem bounds the number of the latter by the index of the eigenvalue) also carry information on the dynamics of the geodesic flow: this is the starting point of Berry's random wave model in quantum chaos, discussed below. For a nontrivial eigenfunction satisfying $-\Delta_g\phi=\lambda\phi$ on a closed $d$-dimensional Riemannian manifold, its nodal set $Z_\phi=\{\phi=0\}$ is typically a hypersurface, whose $(d-1)$-dimensional Hausdorff measure is known as the \emph{nodal volume}; on surfaces one speaks of \emph{nodal length}, while in dimension three the zero set is a nodal surface. Yau's conjecture famously proposed two-sided bounds of order $\sqrt\lambda$ for the nodal volume, with constants depending only on the manifold. Donnelly and Fefferman \cite{DF88} proved these bounds for real-analytic metrics, and subsequent work of Logunov and others established major advances for smooth metrics, including the sharp lower bound and polynomial upper bounds \cite{Logunov18}. The deterministic theory provides an essential point of comparison for probabilistic models: the latter aim not only to estimate nodal volume, but also to describe its mean, variance and limiting distribution.

Research manuscripts released by OpenAI in September 2026 settle the smooth upper bound. On closed surfaces it holds \cite{OpenAISurface26}. In every dimension $d\ge3$ it fails \cite{OpenAICounter26,OpenAIPower26}.\footnote{The preprints \cite{OpenAICounter26,OpenAIPower26} construct counterexamples in dimensions 3, 4 and 5, the first on $\mathbb S^3$. Taking products $\mathbb S^3\times M$ with a compact manifold $M$ of dimension $d-3$, one obtains counterexamples in every dimension $d\ge3$.} These results concern deterministic eigenfunctions and are logically separate from the exact stochastic identities proved below. Since these are recent research announcements, we refer to the accompanying manuscripts for the precise hypotheses and the status of the arguments.

Berry's random wave model offers a complementary probabilistic perspective \cite{Berry02}. The monochromatic planar random wave is a stationary isotropic Gaussian solution of the Helmholtz equation, with covariance expressed through a Bessel function. It is not a random eigenfunction on a compact manifold, and therefore does not fall literally within the compact homogeneous framework of this article. Nevertheless, it provides a basic local model for high-frequency eigenfunctions and a central heuristic source for predictions about nodal-length fluctuations. In particular, the suppression of a naively expected leading-order variance contribution, often called \emph{Berry's cancellation}, has proved fundamental to the subsequent mathematical literature. A rigorous analysis of nodal statistics for planar random waves, including central limit theorems, is provided in \cite{NPR19}.

On the sphere, random spherical harmonics form a canonical compact model. The logarithmic order of the nodal-length variance was established in \cite{Wigman10}, revealing the cancellation mechanism anticipated by Berry. Subsequent work \cite{MRW20} showed that the fourth-order sample trispectrum captures the leading nodal-length fluctuations in the high-energy limit. Thus the nodal problem illustrates a crucial distinction between the mean geometry and its random fluctuations: although the classical Gaussian kinematic formula determines the expected geometric functionals, the leading random component can arise from a relatively high Wiener chaos.

A second benchmark is provided by \emph{arithmetic random waves}, the Gaussian Laplace eigenfunctions on the flat two-dimensional torus. Their spectral support consists of lattice points on circles, so the high-energy geometry is influenced by arithmetic properties of the energy level. The analysis in \cite{KKW13} revealed non-universal variance asymptotics for the nodal length. The subsequent work \cite{MPRW16} obtained an explicit chaos expansion, proved the exact cancellation of the second-order component and identified the fourth chaos as the asymptotically dominant one, leading to non-Gaussian, non-universal limiting laws. The toral case makes especially clear that spectral arithmetic can influence the fluctuations even when the expected nodal length has a simple geometric form.

\subsection{Excursion sets, Lipschitz--Killing curvatures, and Wiener chaos}\label{subsec:chaos-lit}
The nodal literature is indispensable background, but its relevance to the present paper is indirect. In the classical monochromatic models just discussed, the second-chaos projection of nodal length vanishes. Consequently an exact second-order formula does not, by itself, describe the leading nodal fluctuations. Rather, the nodal case provides a compelling reason to understand the entire hierarchy of chaos projections and the exceptional levels at which a particular projection cancels. We establish exact second-order identities for general levels and functionals, not a fourth-chaos theory of nodal volume.

For excursion \emph{area} and related nonlinear geometric observables, the second chaos has a more direct role. Hermite expansions for the excursion area of random spherical eigenfunctions, together with a uniform reduction principle and a functional central limit theorem, were studied in \cite{MW11}. Quantitative limit theory for Hermite transforms and polyspectra was developed in \cite{MW14}, and related Stein--Malliavin approximations for nonlinear functionals of eigenfunctions on higher-dimensional spheres, including excursion volume, were obtained in \cite{MarRossi15}. These works illustrate how Hermite rank and spectral covariance determine the chaotic contributions to high-frequency fluctuations.

The programme extends beyond excursion area to the family of Lipschitz--Killing curvatures, including boundary measure and Euler--Poincar\'e characteristic. Quantitative fluctuations of the Euler--Poincar\'e characteristic were studied in \cite{CM}, while LKCs of arithmetic random waves were investigated in \cite{CMR}. Further contributions concern high-frequency geometry of spherical eigenfunctions \cite{FCMT} and reduction principles based on integration by parts and chaos expansions \cite{Vidotto}. A broader synthesis is given in \cite{M}.

Our results connect the second chaos projection with the expectation. When the field is not homothetic, the latter is not known for general Lipschitz--Killing curvatures computed with respect to the original metric: the formula of Adler and Taylor does not apply. A generalization exists in dimension 3: the paper \cite{PS26} computes the expected LKCs of the excursion sets of a smooth unit-variance Gaussian field on an arbitrary compact Riemannian three-manifold, without assuming that the induced metric $g^f$ is proportional to $g$; the answer involves the eigenvalues of $g^f$ with respect to $g$. The motivating example there is that of spin random fields, whose geometry is studied in \cite{LMRS25} and whose level area is decomposed into chaoses in \cite{PSLevel25}. In the stationary Euclidean case the formula of \cite{PS26} is equivalent to a result of Bierm\'e and Desolneux \cite{BD25}, see \cite[Section~2.1.5]{PS26}. It gives, for instance, the expected LKCs of the excursion sets of stationary fields on three-dimensional flat tori (Example~\ref{ex:rect-torus}).

The recent work \cite{GMPPS} is used directly in this paper.  It concerns \emph{uniform} random waves, that is, random eigenfunctions normalized to have $L^2$-norm one. The Schur-lemma step of the proof of its Theorem~A gives the first half of our argument for the proof of Theorem \ref{thm:overview}. The same paper gives the deterministic bounds on LKCs and Betti numbers of excursion sets of spherical harmonics on which our proof of square-integrability rests (Remark~\ref{rem:L2}).

Recent contributions \cite{ST25,ST26} introduce explicit chaos decompositions for Gaussian nodal volumes on Riemannian manifolds, including non-isotropic settings, and investigate variance asymptotics in the context of Yau's problem. They highlight both the usefulness of exact chaos formulas and the additional analysis required to deduce asymptotic fluctuations. Another direction is provided by Berry--Heisenberg random waves associated with the sub-Laplacian on the Heisenberg group \cite{CT26}. This sub-Riemannian, noncompact model lies outside the compact Riemannian framework considered here, but illustrates the growing geometric reach of random-wave methods.

The Hermite and Wiener chaos expansions used throughout this literature also connect naturally with the Malliavin--Stein approach to quantitative normal approximation; see the monograph \cite{NP12}. In future work, the exact second-order formulas derived below could serve as an input to quantitative central limit theorems, provided that the necessary variance, contraction and higher-chaos estimates can be established.

\subsection{From zeroth-order to higher-order Gaussian kinematic formulas}\label{subsec:higher}
Let $F_u(f)$ be a square-integrable functional of the excursion set $A_u(f)$, such as $\LKC_k(A_u(f))$. Its Wiener chaos decomposition, with respect to the Gaussian coefficients of $f$, is
\begin{equation}\label{eq:intro-chaos}
 F_u(f)=\sum_{q\ge0}\operatorname{Proj}_q[F_u(f)],\qquad
 \operatorname{Proj}_0[F_u(f)]=\E F_u(f).
\end{equation}
In this sense the classical GKF identifies the \emph{zeroth} chaos projection of the excursion LKCs, and it is natural to ask for equally explicit formulas for the higher projections.

The second projection has a special appeal. In the models considered here the first projection vanishes: it is a linear function of the coefficients that is invariant under the group, and a non-trivial irreducible representation has no invariant vector other than zero (Theorem~\ref{thm:overview}). The next term is therefore the second chaos. For many geometric observables, away from the levels at which it vanishes, the second chaos is known to dominate the fluctuations in high-frequency limits. This motivates the problem, but it is \emph{not} an assumption or a conclusion of this paper: we seek exact identities at each fixed eigenvalue, and whether the second chaos dominates the remaining terms in the generality considered here is a separate question.

\subsection{A unifying perspective}\label{subsec:unifying}
One of the original motivations for this paper is Conjecture~1 in \cite{M}, formulated in a survey prepared for the Eighth European Congress of Mathematics. Building on earlier results for random spherical harmonics on $\mathbb S^2$ \cite{CM}, the conjecture proposed a general asymptotic reduction principle for the fluctuations of Lipschitz--Killing curvatures of excursion sets of random eigenfunctions on higher-dimensional spheres.

In the present paper, we address a closely related but distinct question: rather than investigating the asymptotic dominance of the second Wiener chaos, we establish an exact formula for the second-chaos projection itself. On spheres, the leading term of our exact expression agrees with the coefficient appearing in the original conjecture (Section~\ref{subsec:conjecture}). The present approach thus separates the geometric and algebraic structure of the second-order fluctuations from the probabilistic problem of controlling the contribution of higher-order chaoses.

A particularly appealing feature of the second-order Gaussian kinematic formula is its unifying nature. Several results on the fluctuations of geometric functionals of random eigenfunctions, previously established through different and often technically demanding arguments, can now be recovered at the level of second-chaos projections from a single general identity. These include results on critical values of random spherical harmonics \cite{CMW16,CM20} (Remark~\ref{rem:critical-values}), on the Euler--Poincar\'e characteristic of their excursion sets \cite{CM} (Remark~\ref{rem:CM}), and on Lipschitz--Killing curvatures of excursion sets of arithmetic random waves \cite{CMR} (Remark~\ref{rem:CMR}). In these instances the second-chaos coefficient is obtained directly by differentiating the corresponding mean with respect to the threshold. The possibility of a general formula for geometric functionals of random eigenfunctions on Riemannian manifolds was also suggested in \cite{CMR}. Recovering the full asymptotic variance still requires separate control of the higher chaoses.

As said in Section~\ref{subsec:higher}, no asymptotic dominance is claimed in this paper. The available evidence from excursion functionals \cite{CM,MW11,MarRossi15,Vidotto}, together with recent results on Berry's cancellation phenomenon and nodal volumes \cite{GMPPS,ST25,ST26}, however, strongly suggests that, away from exceptional levels, the second Wiener chaos should be asymptotically dominant on spheres of arbitrary dimension and, more generally, on the other two-point homogeneous spaces. Of course, whenever asymptotic dominance holds, the second-order Gaussian kinematic formula also yields immediately the leading-order asymptotics for the variance of the geometric functionals under investigation.

\subsection{Structure of the paper}\label{subsec:structure}

Section~\ref{sec:results} states the results, Section~\ref{sec:examples} compares them with the literature and contains examples, and Section~\ref{sec:proofs} contains the proofs of the results of Section~\ref{sec:results}. Section~\ref{sec:score} proves Theorem~\ref{thm:overview}, from the invariant Gaussian score identity of Proposition~\ref{prop:invariant}. Section~\ref{subsec:proof-two-point} shows that on two-point homogeneous spaces the geometry forces the irreducibility of the eigenspaces, and deduces Corollary~\ref{cor:two-point} from this, from Theorem~\ref{thm:overview} and from the classical GKF; Corollary~\ref{cor:sphere} follows from Corollary~\ref{cor:two-point}. Section~\ref{sec:arw} proves Theorem~\ref{thm:torus} and Corollary~\ref{cor:torus}. It does not use Theorem~\ref{thm:overview}, but Proposition~\ref{prop:blocks}, the version of Proposition~\ref{prop:invariant} for several irreducible blocks, and the classical GKF.

\medskip
\noindent\textbf{Use of artificial intelligence.} During the preparation of this manuscript, the authors used
commercial generative AI tools to assist with the research and the writing. Their use was fundamental and included language editing, mathematical discussions, suggestions for proofs and calculations, identification of potential gaps, and assistance with the organization and drafting of the text. The authors retain full responsibility for the mathematical statements, the correctness of the arguments, the references, and the final content of the paper.

\section{Main results}\label{sec:results}
\subsection{The general identity}\label{subsec:general}

Throughout, $(M,g)$ is a compact Riemannian manifold of dimension $d$ and volume $V=\Vol_g(M)$, and $G$ is a compact group acting on $M$ by isometries. The group acts on functions by $(\gamma\cdot\phi)(x)=\phi(\gamma^{-1}x)$, for $\gamma \in G$. A functional $F$ defined on a $G$-invariant space of functions $E$ is called \emph{$G$-invariant} if $F(\gamma\cdot\phi)=F(\phi)$ for every $\gamma\in G$ and $\phi\in E$.
Let $E\subset C^\infty(M)$ be a subspace of finite dimension $N=\dim E$, let $e_1,\dots,e_N$ be a basis of $E$ that is orthonormal in $L^2(M,dV_g)$, let $X\sim N(0,I_N)$ and let
\[
\phi_{E}:=\sum_{i=1}^NX_ie_i,
\]
denote the \emph{standard Gaussian field supported on $E$}. Indeed $\phi_{E}$ is defined up to equivalence in law, and its law is the standard Gaussian measure on the vector space $E$, endowed with the $L^2(M,dV_g)$ scalar product.

In this setting, $\|X\|^{2}=\int_{M}\phi_{E}^{2}\,dV_g$ has mean $N$, so that the normalized field $f=\sqrt{V/N}\,\phi_{E}$ has average variance one:
$$\frac{1}{V}\int_{M}\E f(x)^{2}\,dV_g(x)=1.$$
In general $\E f(x)^{2}$ is not constant, but $f(x)^2-\E f(x)^2$ is always an element of the second Wiener chaos associated with $f$, and so is its integral over $M$.
\begin{definition}
$$
h_{2}(f):=\int_M\big(f(x)^2-1\big)\,dV_g(x)=\int_M\big(f(x)^2-\E f(x)^2\big)\,dV_g(x)=\frac{V}{N}(\|X\|^2-N).
$$
\end{definition}
The second expression shows that $h_{2}(f)$ is an element of the second Wiener chaos, also when the variance of $f$ is not constant. For a fixed $x\in M$, instead, the integrand $H_{2}(f(x))=f(x)^{2}-1$ of the first expression is an element of the second chaos if and only if $f(x)$ has variance one. This is the case when $E$ is $G$-invariant and $G$ acts transitively on $M$: the law of $\phi_E$, the standard Gaussian measure on $E$, is invariant under the orthogonal action of $G$ on $E$, so that $x\mapsto\E f(x)^{2}$ is $G$-invariant, hence constant, hence equal to one.

The following is the main result of the paper.
\begin{theorem}\label{thm:overview}
Let $E\subset C^\infty(M)$ be an $N$-dimensional $G$-invariant subspace, and let $f=\sqrt{V/N}\,\phi_{E}$, as above. Let $(F_u)_{u\in\R}$ be measurable $G$-invariant functionals on $E$ such that $F_u(c\phi)=F_{u/c}(\phi)$ for all $c>0$, and let $u\in\R$ be such that $\E F_u(f)^2<\infty$. If $u\neq 0$, then $m(v)=\E F_v(f)$ is finite for $v$ in a neighbourhood of $u$ and differentiable at $u$. If, in addition, $G$ acts \textbf{irreducibly} on $E$, then
\begin{equation}\label{eq:main-level}
\J F_u(f)=\begin{cases}
-\frac12 u\,m'(u)\,\frac{h_2(f)}{V}\quad&\text{if }u\neq 0,
\\
 0 &\text{if }u=0.
\end{cases}
\end{equation}
If, moreover, $G$ acts non-trivially on $E$, then $\Proj_1F_u(f)=0$.
\end{theorem}

The non-triviality assumption in the last statement is necessary, but only to exclude the case when $N=1$ and $E$ is spanned by one $G$-invariant function $e$; in such a case the action is irreducible, but trivial. For instance, if $e$ is constant, then $f=X_1$ is constant, and the excursion volume $\Vol(A_u(f))=V\,\mathbf 1\{X_1\ge u\}$ has the non-zero first chaos $V(2\pi)^{-1/2}e^{-u^2/2}X_1$.

Functionals of the excursion set $A_u(\phi)=\{\phi\ge u\}$ satisfy the scaling relation of Theorem~\ref{thm:overview}, because $A_u(c\phi)=A_{u/c}(\phi)$. The basic example is $F_u(\phi)=\LKC_k^g(A_u(\phi))$; others are given in Section~\ref{subsec:nonlocal}.
The scaling relation is not a restriction: a $G$-invariant functional $F$ is $F_1$ for the family $F_u(\phi)=F(\phi/u)$, $u>0$. For this family $m(v)=\E F(f/v)$, and $-\frac12m'(1)=\Psi'(1)$, where $\Psi(c)=\E F(\sqrt c\,f)$ is the mean of $F$ when the field is multiplied by $\sqrt c$; so Theorem~\ref{thm:overview} gives $\J F(f)=\frac{\Psi'(1)}V\,h_2(f)$ for every $G$-invariant $F$ with $\E F(f)^2<\infty$.

The proofs are in Section~\ref{sec:proofs}. For random eigenfunctions on spheres and on the other two-point homogeneous spaces the irreducibility of $E$ is not an assumption: it is forced by the geometry, and Theorem~\ref{thm:overview} takes the form of Corollary~\ref{cor:two-point}.

\begin{remark}[On the hypotheses]\label{rem:hyp}
\emph{(a) Eigenspaces.} The Laplacian commutes with isometries, so every eigenspace of $\Delta_g$ is $G$-invariant. On two-point homogeneous spaces it is irreducible (Section~\ref{subsec:two-point}); on flat tori (Section~\ref{subsec:arw-statement}) and on products (Example~\ref{ex:products}) it may be reducible. The theorem never uses the eigenvalue equation: it applies to any irreducible invariant subspace, in particular to each irreducible block of a reducible eigenspace. This is the case of Examples~\ref{ex:products} and~\ref{ex:spin}.

\emph{(b) The group.} One may take for $G$ the full isometry group or any compact subgroup. A smaller group leaves more functionals invariant, but makes irreducibility a stronger requirement.

\emph{(c) Irreducibility} is meant over the reals: $E$ has no $G$-invariant subspace other than $0$ and $E$. ``Non-trivially'' excludes the case in which $E$ is spanned by a $G$-invariant function; when $G$ is transitive, this means that $E$ is not the space of constants.

\emph{(d) The metric.} The functional $F$ may be defined by means of any auxiliary $G$-invariant structure. For instance, $F_u(\phi)=\LKC_k^{\bar g}(A_u(\phi))$ is allowed for every $G$-invariant metric $\bar g$ on $M$, not only for $\bar g=g$. The identity is the same in all cases; the metric enters through the mean $m(u)$. On two-point homogeneous spaces this freedom is void, see Section~\ref{subsec:two-point}.
\end{remark}

\begin{remark}[Square-integrability]\label{rem:L2}
Theorem~\ref{thm:overview} assumes $F_u(f)\in L^2$, but no regularity of $u\mapsto\E F_u(f)$: differentiability at $u\ne0$ is part of the conclusion. For the LKCs of the excursion sets of random eigenfunctions, square-integrability holds on all the spaces of this paper. The excursion volume is bounded by $V$. On $\mathbb S^d$, the LKCs and the Betti numbers of the excursion sets of a spherical harmonic of degree $\ell$ are bounded by a constant depending only on $d$ and $\ell$ \cite[Lemma~3.8]{GMPPS}; the bound rests on the Thom--Milnor estimates for real algebraic sets. The same argument applies to the projective spaces of Section~\ref{subsec:two-point}, to flat tori and to products of these spaces, since each of them has an algebraic embedding in a Euclidean space under which the eigenfunctions are restrictions of polynomials.\end{remark}

\begin{remark}[Why this is a second-order GKF]
The theorem determines the second chaos projection entirely through the derivative of a mean geometric functional and the universal quadratic statistic $h_2(f)$. When the mean is supplied by the classical GKF, the formula is explicit. The theorem does not identify the full random LKC and does not assert a high-frequency reduction principle.
\end{remark}

\subsection{Two-point homogeneous spaces and spheres}\label{subsec:two-point}

Theorem~\ref{thm:overview} assumes that $E$ is irreducible, and a Laplace eigenspace need not be (Remark~\ref{rem:hyp}(a)). On the following spaces the geometry forces it.

\begin{definition}
A compact connected Riemannian manifold $(M,g)$ is \emph{two-point homogeneous} under a group $G$ of isometries if, whenever $x,y,x',y'\in M$ satisfy $d(x,y)=d(x',y')$, there is $\gamma\in G$ such that $\gamma x=x'$ and $\gamma y=y'$.
\end{definition}

Equivalently, $G$ acts transitively on $M$ and the stabilizer $K$ of a point $o$ acts transitively on the unit sphere of $T_oM$: isometries fixing $o$ commute with the exponential map at $o$, and every point at distance $r$ from $o$ is of the form $\exp_o(rv)$ with $\|v\|=1$. By a theorem of Wang \cite{Wang52}, a compact connected two-point homogeneous space of dimension $d\ge2$ is homeomorphic to a sphere $\mathbb S^d$ or to one of the projective spaces $\mathbb{RP}^d$, $\mathbb{CP}^m$, $\mathbb{HP}^m$ and $\mathbb{OP}^2$. With their standard metrics, these spaces are two-point homogeneous under $SO(d+1)$, $SO(d+1)$, $SU(m+1)$, $Sp(m+1)$ and $F_4$, respectively. Isotropic Gaussian fields on these spaces are a classical subject in probability \cite{Gangolli67,AskeyBingham76}; see \cite{Malyarenko13} for an account.

The transitivity of $K$ on unit tangent vectors has two consequences. A $K$-invariant quadratic form on $T_oM$ is constant on the unit sphere, hence a multiple of $g_o$. Therefore the $G$-invariant metrics on $M$ are the constant multiples of $g$, so that the freedom in the choice of the metric allowed by Remark~\ref{rem:hyp}(d) is void; and every $G$-invariant Gaussian field $f$ is homothetic: the covariance of $\nabla f(x)$ is $c\,g_x$, where $c=\frac1d\E\|\nabla f(x)\|^2$ does not depend on $x$.

\begin{corollary}[Random eigenfunctions on two-point homogeneous spaces]\label{cor:two-point}
Let $(M,g)$ be two-point homogeneous under a compact group $G$, of dimension $d\ge2$. Let $E_\lambda$ be the eigenspace of $-\Delta_g$ with eigenvalue $\lambda>0$, let $N=\dim E_\lambda$ and $f=\sqrt{V/N}\,\phi_{E_\lambda}$.
\begin{enumerate}[label=\textup{(\alph*)},leftmargin=*]
\item $G$ acts irreducibly and non-trivially on $E_\lambda$; so the conclusion of Theorem~\ref{thm:overview} applies to $G$-invariant functionals on $E_{\lambda}$. Moreover, for every $x\in M$, $f(x)$ has variance one and $\nabla f(x)$ has covariance $\frac\lambda d\,g_x$, i.e. $f$ is homothetic.
\item For every $k\in\{0,\dots,d\}$ and $u\in\R$,
\begin{equation}\label{eq:two-point-gkf}
\J\LKC_k^g(A_u(f))=-\frac{u}{2V}\sum_{j=0}^{d-k}\flag{k+j}{j}\LKC_{k+j}(M,g)\Big(\frac\lambda d\Big)^{j/2}\rho_j'(u)\,h_2(f).
\end{equation}
\end{enumerate}
\end{corollary}
The proof is in Section~\ref{subsec:proof-two-point}. On spheres, it gives the following.

Let $f_\ell$ be the variance-one isotropic Gaussian eigenfunction on $\mathbb S^d$, $d\ge2$, with eigenvalue $\lambda_{\ell,d}=\ell(\ell+d-1)$, multiplicity $N_{\ell,d}$ and $s_d=\Vol(\mathbb S^d)$. In an $L^2$-orthonormal eigenbasis,
\[
f_\ell(x)=\sqrt{s_d/N_{\ell,d}}\sum_{m=1}^{N_{\ell,d}}a_mY_{\ell,m}(x),\qquad
h_2(f_\ell)=\int_{\mathbb S^d}(f_\ell^2-1)=\frac{s_d}{N_{\ell,d}}\sum_m(a_m^2-1).
\]
\begin{corollary}[Spherical second-order GKF]\label{cor:sphere}
For $0\le k\le d$, $\ell\ge1$ and every $u\in\R$,
\begin{align}\label{eq:sphere}
\J\LKC_k(A_u(f_\ell))
&=-\frac{u}{2s_d}\left\{\frac{d}{du}\E\LKC_k(A_u(f_\ell))\right\}\,h_2(f_\ell)\\
&=-\frac{u}{2s_d}\sum_{j=0}^{d-k}\flag{k+j}{j}\LKC_{k+j}(\mathbb S^d)
\left(\frac{\lambda_{\ell,d}}d\right)^{j/2}\rho_j'(u)\,h_2(f_\ell).\nonumber
\end{align}
\end{corollary}
The leading term $j=d-k$ of~\eqref{eq:sphere} is the coefficient of Conjecture~1 of \cite{M}, see Section~\ref{subsec:conjecture}.

\subsection{Arithmetic random waves}\label{subsec:arw-statement}

Let $\T^d=\R^d/\mathbb Z^d$, $d\ge2$, be the standard flat torus, of volume $V=1$. For an integer $n\ge1$ such that $\Lambda_n=\{\xi\in\mathbb Z^d:\|\xi\|^2=n\}$ is not empty, the eigenspace $E_n$ of $-\Delta$ with eigenvalue $\lambda_n=4\pi^2n$ has dimension $N_n=|\Lambda_n|$, and the field $f_n=\sqrt{1/N_n}\,\phi_{E_n}$ of Section~\ref{subsec:general} is the \emph{arithmetic random wave}
\begin{equation}\label{eq:arw}
f_n(x)=\frac1{\sqrt{N_n}}\sum_{\xi\in\Lambda_n}a_\xi\,e^{2\pi i\langle\xi,x\rangle},\qquad a_{-\xi}=\overline{a_\xi},
\end{equation}
where the coefficients attached to distinct pairs $\{\xi,-\xi\}$ are independent standard complex Gaussians ($\E a_\xi^2=0$, $\E|a_\xi|^2=1$). The isometries of $\T^d$ are generated by the translations and by the maps $x\mapsto Qx$, where $Q$ is a signed permutation matrix. In general they do not act irreducibly on $E_n$ (Section~\ref{sec:arw}), and Theorem~\ref{thm:overview} does not apply. Its conclusion nevertheless holds for the Lipschitz--Killing curvatures of the excursion sets. This is the second main result of the paper.

\begin{theorem}[Arithmetic random waves]\label{thm:torus}
Let $d\ge2$, $k\in\{0,\dots,d\}$ and $u\in\R$. Then $\Proj_1\LKC_k(A_u(f_n))=0$ and, with $m(u)=\E\LKC_k(A_u(f_n))$,
\begin{equation}\label{eq:torus}
\J\LKC_k(A_u(f_n))=-\frac u2\,m'(u)\,h_2(f_n).
\end{equation}
\end{theorem}

This is formula~\eqref{eq:main-level} of Theorem~\ref{thm:overview}, with $V=1$. The proof, in Section~\ref{sec:arw}, uses the GKF only for fields with the same variance and the same gradient covariance as $f_n$. The explicit form of $m$ gives the second-order GKF for arithmetic random waves, Corollary~\ref{cor:torus}.

\begin{corollary}[Second-order GKF for arithmetic random waves]\label{cor:torus}
In the setting of Theorem~\ref{thm:torus},
\[
\J\LKC_k(A_u(f_n))=-\frac u2\flag d{d-k}\left(\frac{\lambda_n}{d}\right)^{(d-k)/2}\rho_{d-k}'(u)\,h_2(f_n).
\]
For $d=2$ these are the second-chaos projections computed in \cite{CMR}, see Remark~\ref{rem:CMR}.
\end{corollary}

\section{Examples and discussion}\label{sec:examples}
This section compares the results with the literature and collects examples. The proofs are in Section~\ref{sec:proofs}.

\subsection{Relation to \texorpdfstring{\cite{GMPPS}}{[GMPPS]}}\label{subsec:relation}

Theorem~\ref{thm:overview} is obtained by the argument that proves \cite[Theorem~A]{GMPPS}. That theorem is stated for $0$-homogeneous invariant functionals, and says that their second chaos is $\sum_ik_i\|X_i\|^2$ with $\sum_ik_iN_i=0$, where the $X_i$ are the components of $X$ in the irreducible blocks, of dimensions $N_i$; with one block, the second chaos vanishes \cite[Corollary~2.18]{GMPPS}. Homogeneity is used there only for the trace condition $\sum_ik_iN_i=0$. Without it, the same Schur-lemma step gives, for every invariant $F\in L^2$, a second chaos of the form $\sum_ic_i(\|X_i\|^2-N_i)$, and with one block a multiple of $\|X\|^2-N$. The expression of the coefficient as a covariance, $c=\E[F(X)(\|X\|^2-N)]/(2N)$, appears in \cite[Corollary~4.6]{GMPPS} for functionals invariant under the full orthogonal group.

What Theorem~\ref{thm:overview} adds is the statement for functionals that are not homogeneous, under an irreducible group, and the identification of the covariance with a derivative of the mean (the score identity~\eqref{eq:score-proof-derivative}), which turns the coefficient into $-\frac u2m'(u)$ for functionals of excursion sets. Theorem~\ref{thm:overview} at $u=0$ is the case of \cite{GMPPS}. All the second-chaos formulas of Section~\ref{subsec:two-point} and of the examples are applications of Theorem~\ref{thm:overview}; the toral case (Theorem~\ref{thm:torus}) uses the version with several blocks, Proposition~\ref{prop:blocks}, together with the GKF. The \emph{uniform random wave} of \cite{GMPPS} also appears here: when $G$ is transitive, $f/\hat\sigma$, with $\hat\sigma^2=\|X\|^2/N=1+h_2(f)/V$ the empirical variance of the field, is the uniform random wave, it is independent of $\hat\sigma$, and $F_u(f)=F_{u/\hat\sigma}(f/\hat\sigma)$. So the second chaos of Theorem~\ref{thm:overview} comes from the randomness of the level $u/\hat\sigma$ at which the uniform wave is observed.

\subsection{Comparison with Conjecture~1 of \texorpdfstring{\cite{M}}{[M]}}\label{subsec:conjecture}

Let $f_{\ell}$ be the unit-variance random spherical harmonic of degree $\ell$ on $\mathbb S^d$, with eigenvalue $\lambda_{\ell,d}=\ell(\ell+d-1)$. Conjecture~1 of \cite{M} states that, for $k=0,\dots,d$ and as $\ell\to\infty$,
\begin{equation}\label{eq:conj}
\LKC_k(A_u(f_\ell))-\E\LKC_k(A_u(f_\ell))
=-\frac12\flag dk\,u\,\rho_{d-k}'(u)\Big(\frac{\lambda_{\ell,d}}{d}\Big)^{(d-k)/2}\int_{\mathbb S^d}H_2(f_\ell)\,dx
+o_p\big(\ell^{(d-2k+1)/2}\big).
\end{equation}
For $d=2$ this is Theorem~3.1 of \cite{M}, proved in \cite{CM}. Corollary~\ref{cor:sphere} shows that the second chaos of the left-hand side is \emph{exactly}
\[
-\frac{u}{2s_d}\sum_{j=0}^{d-k}\flag{k+j}{j}\LKC_{k+j}(\mathbb S^d)\Big(\frac{\lambda_{\ell,d}}{d}\Big)^{j/2}\rho_j'(u)\int_{\mathbb S^d}H_2(f_\ell)\,dx,\qquad s_d=\Vol(\mathbb S^d).
\]
The term $j=d-k$ is the one in~\eqref{eq:conj}; the terms with $j<d-k$ are of lower order in $\ell$. So the coefficient predicted by the conjecture is correct, and it is the leading part of an exact one. The conjecture itself is a statement about the remainder, that is, about the chaoses of order three and higher, and is not touched by our results for $d\ge3$.

\subsection{Examples and consequences}
For random spherical harmonics on $\mathbb S^d$, the induced metric is $(\lambda_{\ell,d}/d)g$; inserting the classical GKF gives Corollary~\ref{cor:sphere}, an explicit finite-degree identity for every excursion LKC. The same applies to the other two-point homogeneous spaces (Corollary~\ref{cor:two-point} and Example~\ref{ex:projective}). For tensor-product eigenspaces on products of homogeneous spaces, Theorem~\ref{thm:overview} applies to LKCs measured in any invariant metric, see Example~\ref{ex:products}.

All the second-order projections in an irreducible eigenspace are multiples of the same $h_2(f)$. Their joint second-chaos covariance matrix therefore has rank at most one. The coefficient is proportional to $u$, so the second projection vanishes at the nodal threshold $u=0$; this is a cancellation statement, not a conclusion about higher chaoses. On arithmetic tori, the analogous formula is Theorem~\ref{thm:torus}.

\begin{remark}[Zero threshold, Berry cancellation, and higher chaoses]
The second-chaos projections in Corollary~\ref{cor:sphere}
and Theorem~\ref{thm:torus} vanish identically at the nodal threshold $u=0$.
This exact disappearance is a Wiener-chaos interpretation of the
\emph{Berry cancellation} phenomenon. The earlier variance cancellation
for nodal length was identified in the planar random-wave heuristic
\cite{Berry02} and in rigorous analyses of random spherical harmonics
and arithmetic random waves \cite{Wigman10,KKW13}. An explicit
second-chaos cancellation for toral nodal length, together with
fourth-chaos dominance, was established in \cite{MPRW16}; see also
\cite{NPR19,MRW20} for related nodal-length analyses. The connection
between nodal cancellation and second-chaos projections has since
been developed for Euler--Poincar\'e characteristics and other Lipschitz--Killing
curvatures \cite{CM,CMR}, and in broader settings involving nodal
volumes and intersections \cite{Notarnicola21,ST25,GMPPS}.
In particular, \cite{Notarnicola21} studies general cancellation
phenomena for nodal sets and intersections of arithmetic random waves
on the three-torus, and \cite{GMPPS} shows that the cancellation at $u=0$ is a consequence of symmetry and scale invariance alone. The vanishing proved here is an \emph{exact}
second-chaos statement at each admissible frequency; it does not, by
itself, imply that the fourth chaos dominates the fluctuations, nor
does it establish a limiting distribution.
\end{remark}

\begin{remark}[Comparison with previous results on arithmetic random waves]\label{rem:CMR}
In dimension two, Corollary~\ref{cor:torus} can be written out as follows. The expected LKCs in the unit-volume flat metric are
\[
m_2(u)=1-\Phi(u),\qquad m_1(u)=\frac{\sqrt{\pi\lambda_n}}{4}\,\varphi(u),\qquad m_0(u)=\frac{\lambda_n}{4\pi}\,u\varphi(u).
\]
Here $\LKC_1$ is half the boundary length. Differentiating these means and applying Theorem~\ref{thm:torus} yields
\[
\J\LKC_2(A_u(f_n))=\frac12u\varphi(u)\,h_2(f_n),\qquad
\J\LKC_1(A_u(f_n))=\frac{\sqrt{\pi\lambda_n}}{8}\,u^2\varphi(u)\,h_2(f_n),
\]
\[
\J\LKC_0(A_u(f_n))=\frac{\lambda_n}{8\pi}\,u(u^2-1)\varphi(u)\,h_2(f_n).
\]
These identities recover exactly Proposition~3.2 and the coefficients in equation~(2.12) of \cite{CMR}. Since $\Var(h_2(f_n))=2/N_n$ (by~\eqref{eq:h2-torus}), they also recover the second-chaos variance in that work. The earlier derivation used explicit Wiener chaos expansions and integration-by-parts identities, whereas the present approach uses the first-order means and the perturbation argument of Section~\ref{sec:arw}. The general formula suggested in \cite{CMR} is thus realized here at the level of second-chaos projections, independently of any asymptotic dominance assumption.
\end{remark}

\subsection{Explicit formulas on \texorpdfstring{$\mathbb S^2$, $\mathbb S^3$ and $\mathbb S^4$}{the spheres of dimension 2, 3 and 4}}\label{subsec:explicit}
We spell out Corollary~\ref{cor:sphere} in the first three
dimensions.  All LKCs below are measured in the
round metric, and we put
\[
 c=\frac{\lambda_{\ell,d}}d,\qquad
 m_k(u)=\E\LKC_k(A_u(f_\ell)),\qquad
 q_k(u)=\J\LKC_k(A_u(f_\ell)).
\]
In each case
\begin{equation}\label{eq:sphere-explicit-rule}
 q_k(u)=-\frac{u}{2s_d}\,m_k'(u)\,h_2(f_\ell).
\end{equation}
We recall that
\[
 \rho_0'(u)=-\varphi(u),\qquad
 \rho_1'(u)=-u\rho_1(u),\qquad
 \rho_j'(u)=-\sqrt{2\pi}\,\rho_{j+1}(u)\quad(j\ge1),
\]
where $\varphi(u)=(2\pi)^{-1/2}e^{-u^2/2}$; equivalently
$\rho_j'(u)=-(2\pi)^{-(j+1)/2}H_j(u)e^{-u^2/2}$ for $j\ge1$.

\paragraph{The two-sphere.}
Here $s_2=4\pi$, $\lambda_{\ell,2}=\ell(\ell+1)$,
$c=\lambda_{\ell,2}/2$, and the nonzero LKCs of the round sphere
are $\LKC_0(\mathbb S^2)=2$ and $\LKC_2(\mathbb S^2)=4\pi$.
The classical GKF gives
\begin{align*}
 m_0(u)&=2\rho_0(u)+4\pi c\rho_2(u),\\
 m_1(u)&=2\pi^2\sqrt c\,\rho_1(u),\\
 m_2(u)&=4\pi\rho_0(u).
\end{align*}
Consequently, with no limit in $\ell$,
\begin{align}
 q_0(u)&=-\frac{u}{8\pi}
 \left\{2\rho_0'(u)+4\pi c\rho_2'(u)\right\}h_2(f_\ell),
 \label{eq:S2-euler}\\
 q_1(u)&=-\frac{\pi u\sqrt c}{4}\rho_1'(u)h_2(f_\ell),
 \label{eq:S2-boundary}\\
 q_2(u)&=-\frac u2\rho_0'(u)h_2(f_\ell)
 =\frac{u\varphi(u)}2h_2(f_\ell).\label{eq:S2-area}
\end{align}
For example, since $\rho_2(u)=u\varphi(u)/(2\pi)$,
\begin{equation}\label{eq:S2-euler-polynomial}
 m_0(u)=2\{1-\Phi(u)\}+\lambda_{\ell,2}u\varphi(u),\qquad
 q_0(u)=\frac{u\varphi(u)}{8\pi}
 \left\{2+\lambda_{\ell,2}(u^2-1)\right\}h_2(f_\ell).
\end{equation}

\begin{remark}[Comparison with \cite{CM}]\label{rem:CM}
The Euler--Poincar\'e characteristic calculation in dimension two is closely
related to the analysis of excursion-set Euler--Poincar\'e
characteristics in \cite{CM}.  Formula~\eqref{eq:S2-euler-polynomial}
identifies the \emph{exact} second-chaos projection, including the
lower-order term $2u\varphi(u)h_2(f_\ell)/(8\pi)$ as well as the term
proportional to the eigenvalue $\lambda_{\ell,2}$.  In contrast,
\cite{CM} also addresses high-frequency fluctuations and quantitative
Gaussian approximation.  Our identity does not by itself imply that
the second chaos dominates the full variance of the Euler--Poincar\'e characteristic;
this requires a separate analysis of higher chaoses.  At special
levels, in particular $u=0$, the displayed second-chaos projection
vanishes identically.
\end{remark}

\paragraph{The three-sphere.}
The round sphere has volume $s_3=2\pi^2$ and nonzero LKCs
$\LKC_1(\mathbb S^3)=3\pi$, $\LKC_3(\mathbb S^3)=2\pi^2$.
The four mean values are
\begin{align*}
 m_0(u)&=3\pi\sqrt c\,\rho_1(u)+2\pi^2c^{3/2}\rho_3(u),\\
 m_1(u)&=3\pi\rho_0(u)+4\pi^2c\rho_2(u),\\
 m_2(u)&=4\pi^2\sqrt c\,\rho_1(u),\\
 m_3(u)&=2\pi^2\rho_0(u).
\end{align*}
Thus the exact projections are
\begin{align*}
 q_0(u)&=-\frac{u}{4\pi^2}
 \left\{3\pi\sqrt c\,\rho_1'(u)+2\pi^2c^{3/2}\rho_3'(u)\right\}h_2(f_\ell),\\
 q_1(u)&=-\frac{u}{4\pi^2}
 \left\{3\pi\rho_0'(u)+4\pi^2c\rho_2'(u)\right\}h_2(f_\ell),\\
 q_2(u)&=-u\sqrt c\,\rho_1'(u)h_2(f_\ell),\\
 q_3(u)&=-\frac u2\rho_0'(u)h_2(f_\ell).
\end{align*}
In polynomial form, for example,
\[
\begin{aligned}
 q_0(u)&=\frac{u^2\varphi(u)\sqrt c}{4\pi^2}
 \left\{\frac{3\pi}{\sqrt{2\pi}}+\frac{2\pi^2c}{(2\pi)^{3/2}}(u^2-3)\right\}h_2(f_\ell),\\
 q_1(u)&=\frac{u\varphi(u)}{4\pi^2}
 \left\{3\pi+2\pi c(u^2-1)\right\}h_2(f_\ell).
\end{aligned}
\]
These expressions exhibit the zeros of the
second-chaos coefficients other than $u=0$.

\paragraph{The four-sphere.}
Here $s_4=8\pi^2/3$, and the nonzero round-sphere LKCs are
$\LKC_0(\mathbb S^4)=2$,
$\LKC_2(\mathbb S^4)=8\pi$ and
$\LKC_4(\mathbb S^4)=8\pi^2/3$.  The GKF gives
\begin{align*}
 m_0(u)&=2\rho_0(u)+8\pi c\rho_2(u)
          +\frac{8\pi^2}{3}c^2\rho_4(u),\\
 m_1(u)&=4\pi^2\sqrt c\,\rho_1(u)
          +2\pi^3c^{3/2}\rho_3(u),\\
 m_2(u)&=8\pi\rho_0(u)+8\pi^2c\rho_2(u),\\
 m_3(u)&=2\pi^3\sqrt c\,\rho_1(u),\\
 m_4(u)&=\frac{8\pi^2}{3}\rho_0(u).
\end{align*}
Using $2s_4=16\pi^2/3$, their second-chaos projections become
\begin{align*}
 q_0(u)&=-\frac{3u}{16\pi^2}
 \left\{2\rho_0'(u)+8\pi c\rho_2'(u)
      +\frac{8\pi^2}{3}c^2\rho_4'(u)\right\}h_2(f_\ell),\\
 q_1(u)&=-\frac{3u}{16\pi^2}
 \left\{4\pi^2\sqrt c\,\rho_1'(u)
      +2\pi^3c^{3/2}\rho_3'(u)\right\}h_2(f_\ell),\\
 q_2(u)&=-\frac{3u}{16\pi^2}
 \left\{8\pi\rho_0'(u)+8\pi^2c\rho_2'(u)\right\}h_2(f_\ell),\\
 q_3(u)&=-\frac{3\pi u\sqrt c}{8}\rho_1'(u)h_2(f_\ell),\\
 q_4(u)&=-\frac u2\rho_0'(u)h_2(f_\ell).
\end{align*}
In polynomial form,
\[
\begin{aligned}
 q_0(u)&=\frac{3u\varphi(u)}{16\pi^2}
 \left\{2+4c(u^2-1)+\frac{2}{3}c^2(u^4-6u^2+3)\right\}h_2(f_\ell),\\
 q_2(u)&=\frac{3u\varphi(u)}{16\pi^2}
 \left\{8\pi+4\pi c(u^2-1)\right\}h_2(f_\ell).
\end{aligned}
\]

For each fixed $d$ and $\ell$, all second-order
excursion-LKC projections are deterministic multiples of the
single random variable $h_2(f_\ell)$.

\begin{corollary}[Rank-one second-chaos covariance]\label{cor:rank-one}
Writing $m_k(u)=\E\LKC_k(A_u(f_\ell))$, for any $j,k,u,v$,
\[
\operatorname{Cov}(\J\LKC_k(A_u),\J\LKC_j(A_v))
=\frac{uv}{2N_{\ell,d}}m_k'(u)m_j'(v).
\]
In particular, every finite covariance matrix of these projections has rank at most one.
\end{corollary}

\begin{remark}[Exact correlations and asymptotic fluctuations]
Corollary~\ref{cor:rank-one} extends to the present setting the full
correlation phenomenon for chaotic projections of different geometric
functionals, possibly evaluated at different excursion levels, previously
observed in \cite{CM,CMR}. More precisely, whenever the two second-chaos
projections are nonzero, their correlation is exactly $+1$ or $-1$,
according to the signs of their deterministic coefficients.
It is natural to expect corresponding asymptotic full correlations
between the fluctuations of the original geometric functionals in
regimes where their second-chaos components dominate. Such a conclusion,
however, requires additional asymptotic estimates on the remaining
chaoses and is not asserted here.
\end{remark}

The spherical formulas are instances of Corollary~\ref{cor:two-point}, which applies in the same way to the projective spaces (Example~\ref{ex:projective}). On spheres and on projective spaces the dimensions of the eigenspaces tend to infinity with the eigenvalue; on flat tori, by contrast, they are arithmetic and need not grow along every sequence of eigenvalues. An increasing number of Gaussian degrees of freedom is often important for asymptotic Gaussian fluctuation results, but is not a hypothesis here: the identities hold at each fixed eigenvalue, irrespective of the dimension of the eigenspace, which matters when they are compared with high-frequency limit theorems.

\subsection{Further examples}\label{subsec:further-examples}

\begin{example}[Products]\label{ex:products}
Let $(M_i,g_i)$, $i=1,\dots,r$, be compact connected Riemannian manifolds of dimension $d_i$, homogeneous under compact groups $G_i$, and let $E_i$ be a Laplace eigenspace of $M_i$, with eigenvalue $\lambda_i>0$, on which $G_i$ acts absolutely irreducibly. On $M=\prod_iM_i$, with the product metric $g$ and the group $G=\prod_iG_i$, the space $E=\bigotimes_iE_i$ is irreducible, as a tensor product of absolutely irreducible representations, and consists of eigenfunctions with eigenvalue $\sum_i\lambda_i$; in general it is only one of the irreducible blocks of that eigenspace (Remark~\ref{rem:hyp}(a)). Theorem~\ref{thm:overview} applies to it. If every factor is two-point homogeneous (Section~\ref{subsec:two-point}), the metric induced by the field is $g^f=\bigoplus_i(\lambda_i/d_i)\,g_i$, which is not a multiple of $g$ unless the ratios $\lambda_i/d_i$ coincide. This is the situation in which the choice of the metric in Remark~\ref{rem:hyp}(d) matters: Theorem~\ref{thm:overview} holds for the LKCs measured in any $G$-invariant metric, for instance in $g$ and in $g^f$, with the same random variable $h_2(f)$ but with different means; the GKF gives the mean in the metric $g^f$, not in $g$.
\end{example}

\begin{example}[Spin random fields]\label{ex:spin}
Theorem~\ref{thm:overview} does not require Laplace eigenfunctions on a symmetric space. Spin random fields are random sections of non-trivial complex line bundles over $\mathbb S^2$, and can be studied as functions on the rotation group $SO(3)$ \cite{LMRS25}. A spin field of given weight, seen as a function on $SO(3)$ or on $\mathbb S^3$, is a natural candidate for the theorem: one has to choose a real-valued observable, identify the group, and check that the coefficient space is irreducible. The field induces a metric that is not the round one, so that, as for products, the LKCs can be measured in more than one invariant metric. The expected LKCs of spin fields and of other non-isotropic Gaussian fields are computed in \cite{PS26}, and the level-set area of real left-invariant spin fields on $SO(3)$ has an explicit Wiener--It\^o chaos decomposition \cite{PSLevel25}, with which the second chaos given by Theorem~\ref{thm:overview} could be compared. We do not carry out this verification here.
\end{example}

\begin{example}[Projective spaces]\label{ex:projective}
By Wang's theorem (Section~\ref{subsec:two-point}), Corollary~\ref{cor:two-point} applies to a specific list of spaces: the spheres $\mathbb S^d$ and the projective spaces $\mathbb{RP}^d$, $\mathbb{CP}^m$, $\mathbb{HP}^m$ and $\mathbb{OP}^2$, with their standard metrics; every compact connected two-point homogeneous space of dimension $d\ge2$ is homeomorphic to one of them. The spheres are the subject of Corollary~\ref{cor:sphere} and of Section~\ref{subsec:explicit}. To apply Corollary~\ref{cor:two-point}(b) on $\mathbb{CP}^m$, $m\ge2$, one has to take the Fubini--Study metric of holomorphic sectional curvature $4$.\end{example}

\begin{example}[A non-isotropic torus]\label{ex:rect-torus}
On some flat tori Theorem~\ref{thm:overview} applies directly, although the field is not isotropic. Let $\T_a=\R^2/(\mathbb Z\times a\mathbb Z)$ with $a^2$ irrational, of volume $V=a$, let $p,q\ge1$ be integers, and let $E$ be the eigenspace of $-\Delta$ with eigenvalue $4\pi^2(p^2+q^2/a^2)$. Since $a^2$ is irrational, its frequencies are the four vectors $(\pm p,\pm q/a)$, and $E$ is the sum of two planes, one for each pair $\pm\xi$ of frequencies, as in Section~\ref{sec:arw}; they are irreducible and not equivalent under translations, and are exchanged by the isometry $(x,y)\mapsto(-x,y)$. So the isometries act irreducibly and non-trivially on $E$, and Theorem~\ref{thm:overview} applies. The field $f$ is stationary, with gradient covariance $\Sigma=4\pi^2\operatorname{diag}(p^2,q^2/a^2)$, which is not a multiple of the identity because $a$ is irrational; so the GKF in the flat metric does not give the means. The Euler--Poincar\'e characteristic does not depend on the metric, and the GKF in the induced metric $g^f=\Sigma$ gives $\E\chi(A_u(f))=\Vol_{g^f}(\T_a)\,\rho_2(u)=4\pi^2pq\,\rho_2(u)$, whence
\[
\J\chi(A_u(f))=-\frac{2\pi^2pq}{a}\,u\,\rho_2'(u)\,h_2(f).
\]
More generally, for any stationary field on a flat torus the expected Euler--Poincar\'e characteristic $\LKC_{0}$, boundary volume $\LKC_{d-1}$ and volume $\LKC_{d}$ of the excursion sets are known in every dimension: the first is Adler's formula \cite{Adler81}, \cite[Chapters~11--12]{AT}, the second follows from the Kac--Rice formula, and the third is immediate. In dimension three all the expected LKCs are known \cite{PS26}, including $\LKC_{1}$; for $d\ge4$ and $0<k<d-1$ we know of no formula. Whenever the eigenspace is irreducible, Theorem~\ref{thm:overview} turns each of these means into a second-chaos formula.
\end{example}

\subsection{Betti numbers, connected components and critical point counts}\label{subsec:nonlocal}
Theorem~\ref{thm:overview} does not require $F$ to be an integral of a local quantity, nor to be continuous. This is the point of the symmetry argument, and it gives statements that are not accessible through Kac--Rice formulas or pointwise Hermite expansions. Let $f_\ell$ be a unit-variance random spherical harmonic on $\mathbb S^d$, $d\ge2$, $\ell\ge1$, let $s_d=\Vol(\mathbb S^d)$, and let $N_{\ell,d}$ be the dimension of its eigenspace, as in Section~\ref{subsec:two-point}. Recall that $h_2(f_\ell)=\int_{\mathbb S^d}H_2(f_\ell(x))\,dx$.

\begin{corollary}\label{cor:betti-critical}
For $F_u=\beta_j(A_u(f_\ell))$, with Betti numbers taken over a fixed field, or for $F_u$ the number of critical points of Morse index $r$ with value at least $u$, put $m(u)=\E F_u$. For $u\neq0$,
\begin{equation}\label{eq:components}
\J F_u=-\frac{u}{2s_d}\,m'(u)\,h_2(f_\ell),\qquad
\Var(F_u)\ge\frac{u^2}{2N_{\ell,d}}\,m'(u)^2.
\end{equation}
At zero the second chaos vanishes. The same statements hold for the count summed over all indices.
\end{corollary}

\begin{proof}
The functionals are rotation invariant and satisfy $F_u(c\phi)=F_{u/c}(\phi)$ for $c>0$. Both functionals are bounded at fixed degree by semialgebraic complexity bounds, by the same arguments used in \cite[Lemma~3.8]{GMPPS}. Thus both functionals are square-integrable. Theorem~\ref{thm:overview} applies, and the variance inequality follows from orthogonality, which gives $\Var(F_u)\ge\Var(\J F_u)$, and $\Var(h_2(f_\ell))=2s_d^2/N_{\ell,d}$.
\end{proof}

In particular $\beta_0$ counts connected components. Its mean is not known in closed form (for nodal domains, its order of magnitude is the theorem of Nazarov and Sodin \cite{NS09}), but~\eqref{eq:components} says that its dependence on the level controls the second chaos, and bounds the variance from below, at every fixed degree. Covariance formulas for component counts of stationary fields are given in \cite{BMM25}, and the giant component of excursion sets of spherical ensembles is studied in \cite{MWGiant26}; it would be interesting to compare~\eqref{eq:components} with these results.

Means for critical point counts on spheres are studied in \cite{ChengSchwartzman18}, where they are computed explicitly, so that~\eqref{eq:components} gives the second chaos in closed form. If $p_{\ell,r}(t)$ denotes the intensity density of critical values of index $r$, the second chaos of their count in $[a,b]$ is
\[
\frac{a\,p_{\ell,r}(a)-b\,p_{\ell,r}(b)}{2s_d}\,h_2(f_\ell).
\]
Here the density is obtained by the one-point Kac--Rice formula; at zero the endpoint contribution is zero. Fixed levels are almost surely regular, by transversality of the joint value-gradient evaluation. The formula follows by subtracting the two upper-tail counts. It vanishes precisely when the two endpoint contributions coincide. The total critical point count and the nodal Betti numbers are scale invariant, so their second chaos vanishes, as in \cite{GMPPS}. The alternating sums of excursion Betti numbers and of critical point counts weighted by $(-1)^{d-r}$ both recover the Euler--Poincar\'e characteristic and hence its second-chaos identity, Corollary~\ref{cor:two-point}(b) with $k=0$.

\begin{remark}[Comparison with critical value fluctuations on $\mathbb S^2$]\label{rem:critical-values}
The leading variance for critical values in an interval $I=[a,b]$ was obtained in \cite{CMW16}, and the reduction principle identifying the dominant second-chaos term was established in \cite{CM20}. In the notation of \cite{CMW16}, the limiting normalized density and the variance kernel satisfy
\[
\pi^c_1(t)=\frac{\sqrt3}{\sqrt{8\pi}}\,\big(2e^{-t^2}+t^2-1\big)e^{-t^2/2},\qquad
p^c_3(t)=\frac1{\sqrt3}\,\frac{d}{dt}\{t\pi^c_1(t)\}.
\]
The latter identity follows by direct differentiation of the former and comparison with the explicit kernel in \cite{CMW16}. To justify the endpoint limit without differentiating an asymptotic remainder, put $\lambda=\ell(\ell+1)$ and $\kappa=1-2/\lambda$. For $\ell\ge2$, the one-point Kac--Rice formula gives the exact intensity density
\[
p_\ell(t)=\lambda\varphi(t)\big\{t^2-\kappa+2\kappa e^{-t^2/\kappa}\big\}.
\]
Indeed, conditional on the field value $t$ and zero gradient, the Hessian has trace $-\lambda t$ and its two traceless coordinates are independent centred Gaussians of variance $\lambda(\lambda-2)/8$. Its determinant is therefore distributed as $\lambda^2(t^2-\kappa Z)/4$, where $Z$ is exponential of mean one. Multiplying its expected absolute value by the gradient density and the sphere area gives the displayed formula. In particular $p_\ell(t)/\lambda\to2\pi^c_1(t)/\sqrt3$ pointwise. Consequently, for the number $\mathcal N^c_\ell(I)$ of critical points of $f_\ell$ with value in $I$,
\[
\J\mathcal N^c_\ell(I)=-\frac{\lambda}{4\pi}\Big(\int_Ip^c_3(t)\,dt\Big)h_2(f_\ell)+o_{L^2}(\ell^{3/2}),
\]
where the sign is fixed by the upper-tail score identity. Since $\Var(h_2(f_\ell))=32\pi^2/(2\ell+1)$, the leading variance is $\ell^3\big(\int_Ip^c_3(t)\,dt\big)^2+o(\ell^3)$, exactly the coefficient of \cite{CMW16,CM20}. The signed expression in equation~(1.9) of the arXiv version of \cite{CM20} has the opposite sign with the displayed convention for $p^c_3$; this does not affect its variance coefficient. The relevant first-order expressions were already available in the earlier literature, but their direct relationship with the second-chaos coefficient through threshold differentiation was not recognized there.
\end{remark}

\section{Proofs}\label{sec:proofs}
\subsection{The invariant Gaussian score identity}\label{sec:score}
Recall that, in a regular parametric statistical model with density $p_\theta(x)$, the derivative of the expected value of a statistic $T(X)$ can be expressed as its covariance with the score function:
\[
\frac{d}{d\theta}\E_\theta[T(X)]=\operatorname{Cov}_\theta\Big(T(X),\frac{\partial}{\partial\theta}\log p_\theta(X)\Big).
\]
The crucial observation for our purposes is that, in a centred Gaussian scale family parametrized by the variance, the score function belongs entirely to the second Wiener chaos: for $X\sim N(0,vI_N)$ it is $(\|X\|^2-Nv)/(2v^2)$, which equals $\frac12(\|X\|^2-N)$ at $v=1$. The following proposition combines this elementary statistical identity with Schur's lemma.
\begin{proposition}\label{prop:invariant}
Let a compact group act orthogonally and irreducibly on $\R^N$. If $X\sim N(0,I_N)$ and $F(X)\in L^2$ is invariant, then $\Psi(v)=\E F(\sqrt v X)$ is differentiable at $v=1$ and
\[
\J F(X)=\frac{\Psi'(1)}N(\|X\|^2-N).
\]
\end{proposition}
\begin{proof}
The first step, up to \eqref{eq:score-proof-coefficient}, is the Schur-lemma argument in the proof of \cite[Theorem~A]{GMPPS}; the second is the score identity recalled above, for the family $N(0,vI_N)$. We include both to make the normalization explicit.

Every element of the second Wiener chaos of $X$ is a centred quadratic polynomial: there is a unique real symmetric matrix $A=(a_{ij})$ such that
\[
 \J F(X)=\sum_{i,j=1}^N a_{ij}(X_iX_j-\delta_{ij})
       =X^\top AX-\operatorname{tr}A.
\]
Uniqueness follows from the identity
\[
 \E\!\left[(X^\top AX-\operatorname{tr}A)
            (X^\top BX-\operatorname{tr}B)\right]
       =2\operatorname{tr}(AB)
\]
for symmetric matrices $A,B$, a consequence of Wick's formula.

Let $U(\gamma)$ denote the orthogonal matrix associated with an element $\gamma$ of the group. The Gaussian measure is invariant under $U(\gamma)$, hence the orthogonal projection onto the second chaos commutes with this action. Since $F(U(\gamma)X)=F(X)$, we obtain
\[
 X^\top U(\gamma)^\top A\, U(\gamma)X-\operatorname{tr}A
 =X^\top AX-\operatorname{tr}A,
\]
and by uniqueness $U(\gamma)^\top A\,U(\gamma)=A$. The eigenspaces of the symmetric matrix $A$ are therefore invariant under the group, and irreducibility implies that $A=cI_N$ for some real number $c$ (this holds whatever the type, real, complex or quaternionic, of the representation). Thus
\begin{equation}\label{eq:score-proof-radial}
 \J F(X)=c(\|X\|^2-N).
\end{equation}
By orthogonality of the Wiener chaoses and $\E[(\|X\|^2-N)^2]=2N$,
\begin{equation}\label{eq:score-proof-coefficient}
 c=\frac1{2N}\E\!\left[F(X)(\|X\|^2-N)\right].
\end{equation}

To identify the covariance on the right-hand side, let $p_v$ be the density of $\sqrt vX$ on $\R^N$:
\[
 p_v(y)=(2\pi v)^{-N/2}
        \exp\!\left(-\frac{\|y\|^2}{2v}\right),
 \qquad
 \Psi(v)=\int_{\R^N}F(y)p_v(y)\,dy,
\]
\[
 \frac{\partial p_v(y)}{\partial v}
 =\frac{\|y\|^2-Nv}{2v^2}\,p_v(y).
\]
At $v=1$ this gives
\begin{equation}\label{eq:score-proof-derivative}
 \Psi'(1)=\frac12\E\!\left[F(X)(\|X\|^2-N)\right].
\end{equation}
Differentiation under the integral is valid for $F\in L^2(p_1)$: for $v$ in a small neighbourhood of $1$, with $v<2$, the ratio $\partial_v p_v/p_1$ is bounded by a function in $L^2(p_1)$, and Cauchy--Schwarz applies. The same bound shows that $\Psi(v)$ is finite for $0<v<2$. Combining \eqref{eq:score-proof-coefficient} and \eqref{eq:score-proof-derivative} yields $c=\Psi'(1)/N$.
\end{proof}

\begin{remark}
Identity~\eqref{eq:score-proof-derivative} requires only $F\in L^2$. For smooth $F$ it can be written as $\Psi'(1)=\frac12\E\langle X,\nabla F(X)\rangle$, by Gaussian integration by parts. This second form is not available for the functionals of this paper: the Euler--Poincar\'e characteristic of an excursion set, for instance, is piecewise constant in $X$, so that its gradient vanishes almost everywhere while $\Psi'(1)\ne0$.
\end{remark}

When the representation is reducible, the same argument gives less, but still something.

\begin{proposition}[Several blocks]\label{prop:blocks}
Let a compact group act orthogonally on $\R^N=V_1\oplus\dots\oplus V_r$, where the $V_i$ are mutually orthogonal, invariant, irreducible and pairwise non-equivalent, of dimensions $N_i$. Write $X=(X_1,\dots,X_r)\sim N(0,I_N)$ accordingly. If $F(X)\in L^2$ is invariant, then
\[
\J F(X)=\sum_{i=1}^rc_i\big(\|X_i\|^2-N_i\big),\qquad c_i=\frac1{N_i}\,\frac{\partial\Psi}{\partial v_i}(1,\dots,1),
\]
where $\Psi(v_1,\dots,v_r)=\E F\big(\sqrt{v_1}X_1,\dots,\sqrt{v_r}X_r\big)$.
\end{proposition}
\begin{proof}
As above, $\J F(X)=X^\top AX-\tr A$ with $A$ symmetric and commuting with the group. The block $A_{ij}\colon V_j\to V_i$ of $A$ intertwines the two representations; its kernel and its image are invariant subspaces, so it is zero or an isomorphism, and for $i\neq j$ it is zero because $V_i$ and $V_j$ are not equivalent. Each diagonal block is scalar by the argument of Proposition~\ref{prop:invariant}. This gives the form of $\J F$, which is the Schur step of \cite[Theorem~A]{GMPPS}. Since the $X_i$ are independent, $\E[F(X)(\|X_i\|^2-N_i)]=2N_ic_i$, and differentiating the Gaussian density of the $i$-th block with respect to its variance gives, as in \eqref{eq:score-proof-derivative}, $\partial_{v_i}\Psi(1,\dots,1)=\frac12\E[F(X)(\|X_i\|^2-N_i)]$.
\end{proof}

\begin{proof}[Proof of Theorem~\ref{thm:overview}]
The map $y\mapsto\sum_iy_ie_i$ is an isometry from $\R^N$ onto $E$ with the $L^2(dV_g)$ scalar product. Since $G$ acts on $M$ by isometries, it preserves $dV_g$, hence it acts on $E$, and through this isometry on $\R^N$, by orthogonal transformations $U(\gamma)$, $\gamma\in G$; this action is irreducible, or non-trivial, if and only if the one on $E$ is. Put $\tilde F(y)=F_u\big(\sqrt{V/N}\sum_iy_ie_i\big)$, so that $F_u(f)=\tilde F(X)$. Then $\tilde F$ is invariant and $\tilde F(X)\in L^2$.

\emph{The derivative of the mean.} Let $\Psi(c)=\E F_u(\sqrt c\,f)=\E\tilde F(\sqrt c\,X)$. The last part of the proof of Proposition~\ref{prop:invariant}, which does not use irreducibility, shows that $\Psi$ is finite on $(0,2)$ and differentiable at $c=1$. By the scaling relation, $\Psi(c)=m(u/\sqrt c)$. If $u\neq0$, the map $c\mapsto u/\sqrt c$ is a diffeomorphism of a neighbourhood of $1$ onto a neighbourhood of $u$, with derivative $-u/2$ at $c=1$; hence $m$ is finite near $u$ and differentiable at $u$, and $\Psi'(1)=-\frac u2m'(u)$. If $u=0$, then $\Psi$ is constant, and $\Psi'(1)=0$.

\emph{The second chaos.} If $G$ acts irreducibly, Proposition~\ref{prop:invariant} gives
\[
\J F_u(f)=\frac{\Psi'(1)}{N}\big(\|X\|^2-N\big)=\frac{\Psi'(1)}{V}\,h_2(f),
\]
by the last expression of $h_2(f)$. With the value of $\Psi'(1)$ found above, this is~\eqref{eq:main-level}.

\emph{The first chaos.} It is $\Proj_1F_u(f)=\langle a,X\rangle$ with $a=\E[\tilde F(X)X]$. Since $U(\gamma)X$ has the same law as $X$ and $\tilde F$ is invariant,
\[
a=\E\big[\tilde F(U(\gamma)X)\,U(\gamma)X\big]=U(\gamma)\,\E\big[\tilde F(X)X\big]=U(\gamma)a
\qquad\text{for every }\gamma\in G .
\]
If $a\neq0$, the line $\R a$ is invariant, hence equal to $\R^N$ by irreducibility, and $G$ acts trivially on it. So $a=0$ when the action is non-trivial.
\end{proof}

\subsection{Two-point homogeneous spaces and spheres}\label{subsec:proof-two-point}
\begin{proof}[Proof of Corollary~\ref{cor:two-point}]
(a) That every eigenspace is irreducible under the isometry group of a compact two-point homogeneous space is classical \cite{Gine75,Helgason84}. We include the short argument, because it shows where the geometry enters. Fix $o\in M$, let $K$ be its stabilizer in $G$, and let $E_\lambda^K$ be the space of $K$-invariant elements of $E_\lambda$.

\emph{Every non-zero $G$-invariant subspace $W\subset E_\lambda$ contains a non-zero element of $E_\lambda^K$.} Some $w\in W$ satisfies $w(o)\ne0$: otherwise $w(\gamma o)=(\gamma^{-1}\cdot w)(o)=0$ for all $w\in W$ and $\gamma\in G$, and $W=0$ because $G$ is transitive. The average $\int_Kk\cdot w\,dk$ with respect to the Haar probability of $K$ belongs to $W$, is $K$-invariant, and takes the value $w(o)\neq0$ at $o$.

\emph{$\dim E_\lambda^K\le1$.} Let $\varphi_1,\varphi_2\in E_\lambda^K$ and $r(x)=d(o,x)$. Since $K$ acts transitively on each geodesic sphere $S(o,r)$, we can write $\varphi_i=\psi_i\circ r$. Fix $\varepsilon>0$ smaller than the injectivity radius of $M$. For $0<r<\varepsilon$ the function $r$ is smooth with $\|\nabla r\|=1$, and $\Delta_gr$ is $K$-invariant, hence a function $a(r)$ of $r$ alone. The equation $-\Delta_g\varphi_i=\lambda\varphi_i$ becomes
\[
\psi_i''+a(r)\,\psi_i'+\lambda\psi_i=0,\qquad 0<r<\varepsilon .
\]
Let $A(r)$ be the $(d-1)$-volume of $S(o,r)$. By the divergence theorem, $A'(r)=\int_{S(o,r)}\Delta_gr=a(r)A(r)$, so that the Wronskian $\mathcal W=\psi_1\psi_2'-\psi_2\psi_1'$ satisfies $(A\mathcal W)'=0$. The functions $\psi_i$ and $\psi_i'$ are bounded by $\sup|\varphi_i|$ and $\sup\|\nabla\varphi_i\|$, while $A(r)\to0$ as $r\to0$, because $d\ge2$. Hence $A\mathcal W\equiv0$, and $\mathcal W\equiv0$ on $(0,\varepsilon)$. Fix $r_0\in(0,\varepsilon)$ and $(\alpha,\beta)\neq(0,0)$ such that $\psi=\alpha\psi_1+\beta\psi_2$ satisfies $\psi(r_0)=\psi'(r_0)=0$. Then $\psi\equiv0$ on $(0,\varepsilon)$, so that the eigenfunction $\alpha\varphi_1+\beta\varphi_2$ vanishes on the geodesic ball of radius $\varepsilon$ about $o$, and therefore on $M$, by unique continuation \cite{Aronszajn57}.

If $W\subset E_\lambda$ is invariant and $W\neq0,E_\lambda$, then $W^\perp$ is invariant as well, because $G$ acts orthogonally, and the first step gives two orthogonal non-zero elements of $E_\lambda^K$, against the second. So $G$ acts irreducibly on $E_\lambda$. The action is non-trivial: a $G$-invariant function is constant, because $G$ is transitive, and the constants are not eigenfunctions with eigenvalue $\lambda>0$.

The variance of $f(x)$ is one, as observed before Theorem~\ref{thm:overview}, and the covariance of $\nabla f(x)$ is $c\,g_x$ with $c=\frac1d\E\|\nabla f(x)\|^2$, by two-point homogeneity. Integrating over $M$, which has no boundary, and using Green's formula,
\[
\int_M\E\|\nabla f\|^2\,dV_g=\frac VN\sum_{i=1}^N\int_M\|\nabla e_i\|^2\,dV_g=\frac VN\sum_{i=1}^N\int_Me_i\,(-\Delta_ge_i)\,dV_g=\lambda V ,
\]
so that $\E\|\nabla f(x)\|^2=\lambda$ and $c=\lambda/d$.

(b) By Remark~\ref{rem:L2}, $\LKC_k^g(A_u(f))\in L^2$, so that, by (a), Theorem~\ref{thm:overview} applies to the family $F_u=\LKC_k^g(A_u(\cdot))$. The GKF \cite[Chapters~11--12]{AT} applies to $f$. The field is a.s.\ smooth, being a finite combination of smooth functions, and $(f(x),\nabla f(x))$ is non-degenerate at every $x$: the two are uncorrelated, since $\E f\nabla f=\frac12\nabla\E f^2=0$, and by (a) their covariances are $1$ and $\frac\lambda d\,g_x$. In \cite{AT} the joint law of $\nabla f(x)$ and $\nabla^2f(x)$ is also assumed non-degenerate. This is not needed: the non-degeneracy of $(f(x),\nabla f(x))$ already implies that $u$ is a.s.\ a regular value of $f$, that $f$ is a.s.\ a Morse function \cite{LS-DiffTop}, and that the Kac--Rice formula holds for its critical points \cite{KacRiceTransverse}. The assumption may in fact fail: for spherical harmonics of degree one, $\nabla^2f=-f\,g$.

By (a), $g^f=\frac\lambda d\,g$, so that the mean $m(u)=\E\LKC_k^g(A_u(f))$ is given by~\eqref{eq:intro-gkf} with $c=\lambda/d$. Insert it in~\eqref{eq:main-level}. For $u=0$ both sides of~\eqref{eq:two-point-gkf} vanish, by Theorem~\ref{thm:overview}.
\end{proof}

\begin{proof}[Proof of Corollary~\ref{cor:sphere}]
The sphere is two-point homogeneous under $SO(d+1)$, and the spherical harmonics of degree $\ell$ form the eigenspace with eigenvalue $\lambda_{\ell,d}$. Square-integrability holds by \cite[Lemma~3.8]{GMPPS}, see Remark~\ref{rem:L2}. The first identity follows from Corollary~\ref{cor:two-point}(a) and Theorem~\ref{thm:overview}, the second is Corollary~\ref{cor:two-point}(b).
\end{proof}

\subsection{Arithmetic random waves}\label{sec:arw}

We keep the notation of Section~\ref{subsec:arw-statement}, and we fix a set $\Lambda_n^+$ containing one element of each pair $\{\xi,-\xi\}\subset\Lambda_n$. The LKCs are measured in the flat metric $g$ of $\T^d$.

\emph{The blocks.} For $\xi\in\Lambda_n^+$ let $E_\xi\subset E_n$ be the plane spanned by $\cos(2\pi\langle\xi,x\rangle)$ and $\sin(2\pi\langle\xi,x\rangle)$, so that $E_n=\bigoplus_{\xi\in\Lambda_n^+}E_\xi$, orthogonally. Write $a_\xi=(X_{\xi,1}+iX_{\xi,2})/\sqrt2$. Then the component of $f_n$ in $E_\xi$ is $\sqrt{2/N_n}\,\big(X_{\xi,1}\cos(2\pi\langle\xi,x\rangle)-X_{\xi,2}\sin(2\pi\langle\xi,x\rangle)\big)$, the vectors $X_\xi=(X_{\xi,1},X_{\xi,2})$ are independent standard Gaussian vectors of $\R^2$, and $\|X_\xi\|^2=2|a_\xi|^2$. By the last expression in the definition of $h_2$,
\begin{equation}\label{eq:h2-torus}
h_2(f_n)=\frac1{N_n}\big(\|X\|^2-N_n\big)=\frac2{N_n}\sum_{\xi\in\Lambda_n^+}\big(|a_\xi|^2-1\big).
\end{equation}
The translated field $f_n(\cdot-y)$, $y\in\R^d$, has coefficients $a_\xi e^{-2\pi i\langle\xi,y\rangle}$: the translation rotates $X_\xi$ by the angle $-2\pi\langle\xi,y\rangle$. Since $\xi\neq0$, every rotation of $E_\xi$ is obtained in this way, so that each $E_\xi$ is irreducible under translations; and $E_\xi$, $E_\eta$ are not equivalent for $\xi\ne\eta$ in $\Lambda_n^+$, because their characters $y\mapsto2\cos(2\pi\langle\xi,y\rangle)$ and $y\mapsto2\cos(2\pi\langle\eta,y\rangle)$ are different. The map $x\mapsto Qx$, for a signed permutation matrix $Q$, sends the plane of $\xi$ to the plane of $\pm Q\xi$. So the isometries act irreducibly on $E_n$ if and only if the signed permutations act transitively on the pairs $\{\xi,-\xi\}\subset\Lambda_n$, which is not the case in general: for $d=2$ and $n=25$, the points $(5,0)$ and $(3,4)$ lie in different orbits.

\emph{What has to be proved.} Fix $k$ and $u$, and put $F(\phi)=\LKC_k(A_u(\phi))$. This functional is invariant under all isometries of $\T^d$. For $v=(v_\xi)\in(0,\infty)^{\Lambda_n^+}$, let $f_n^v$ be the field obtained from $f_n$ by multiplying $a_\xi$ and $a_{-\xi}$ by $\sqrt{v_\xi}$, for every $\xi\in\Lambda_n^+$, and let $\Psi(v)=\E F(f_n^v)$. Since $F(f_n)\in L^2$ (Remark~\ref{rem:L2}), Proposition~\ref{prop:blocks}, applied to the translations, gives
\begin{equation}\label{eq:torus-blocks}
\J F(f_n)=\sum_{\xi\in\Lambda_n^+}b_\xi\big(|a_\xi|^2-1\big),\qquad b_\xi=\frac{\partial\Psi}{\partial v_\xi}(\mathbf 1)=\E\big[F(f_n)\big(|a_\xi|^2-1\big)\big],
\end{equation}
where $\mathbf 1=(1,\dots,1)$. (In the notation of Proposition~\ref{prop:blocks}, $N_\xi=2$ and $b_\xi=2c_\xi$.) Comparing with~\eqref{eq:h2-torus}, $\J F(f_n)$ is a multiple of $h_2(f_n)$ if and only if $b_\xi$ does not depend on $\xi$. Symmetry alone does not give this: the signed permutations permute the blocks, so that $b_\xi$ is constant on their orbits, but they are not transitive in general.

\emph{Strategy.} The proof uses, in addition, the GKF. By~\eqref{eq:intro-gkf}, the mean of $F$ at a unit-variance field with gradient covariance $c\,I_d$ depends only on $c$. Changing the variances $v_\xi$ in the directions that preserve the variance and the gradient covariance of $f_n$ does not change $\Psi$, so that $b=(b_\xi)$ is orthogonal to all these directions (Step~1). This forces $b_\xi$ to be a quadratic form in $\xi$ (Step~2), and the symmetries make it a multiple of $\|\xi\|^2=n$ (Step~3). The constant is found by multiplying $f_n$ by a scalar (Step~4).

\begin{proof}[Proof of Theorem~\ref{thm:torus}]
We use twice the following fact: \emph{a symmetric $d\times d$ matrix that commutes with every signed permutation matrix is a multiple of $I_d$}. Indeed, commuting with the diagonal matrices of signs makes it diagonal, and commuting with the permutation matrices makes its diagonal entries equal.

\emph{Step 1: perturbations that do not change the mean.} Let $w=(w_\xi)\in\R^{\Lambda_n^+}$ be such that
\begin{equation}\label{eq:torus-w}
\sum_{\xi\in\Lambda_n^+}w_\xi\,\xi\xi^\top=0 ,
\end{equation}
and, for $|t|$ small, let $f^t=f_n^{\mathbf 1+tw}$. It is a smooth centred stationary Gaussian field with covariance
\[
\E f^t(x)f^t(y)=\frac1{N_n}\sum_{\xi\in\Lambda_n}(1+tw_\xi)\,e^{2\pi i\langle\xi,x-y\rangle},\qquad w_{-\xi}:=w_\xi .
\]
Hence
\[
\Var f^t(x)=1+\frac{2t}{N_n}\sum_{\xi\in\Lambda_n^+}w_\xi,\qquad
\E\big[\nabla f^t(x)\,\nabla f^t(x)^\top\big]=\frac{4\pi^2}{N_n}\sum_{\xi\in\Lambda_n}\xi\xi^\top+\frac{8\pi^2t}{N_n}\sum_{\xi\in\Lambda_n^+}w_\xi\,\xi\xi^\top .
\]
The last sum vanishes by~\eqref{eq:torus-w}, and so does $\sum_\xi w_\xi$, which is $1/n$ times its trace. The sum over $\Lambda_n$ commutes with every signed permutation matrix, because these matrices map $\Lambda_n$ onto itself; by the fact above it is a multiple of $I_d$, and its trace is $nN_n$. Therefore, for every small $t$, the field $f^t$ has variance one and gradient covariance $\frac{\lambda_n}d I_d$, exactly as $f_n$: its induced metric is $g^{f^t}=\frac{\lambda_n}d\,g$.

The GKF applies to $f^t$ by the argument in the proof of Corollary~\ref{cor:two-point}(b), which uses only that the field is a.s.\ smooth and that $(f^t(x),\nabla f^t(x))$ is non-degenerate; here the two are uncorrelated, by stationarity, with covariances $1$ and $\frac{\lambda_n}dI_d$. By~\eqref{eq:intro-gkf}, the mean $\E\LKC_k(A_u(f^t))$ depends only on $u$ and on $g^{f^t}$, so that $\Psi(\mathbf 1+tw)=\E F(f^t)$ does not depend on $t$.

On the other hand, $f^t$ is obtained from $f_n$ by replacing the law $N(0,I_2)$ of each $X_\xi$ with $N(0,(1+tw_\xi)I_2)$. The derivative at $t=0$ of the logarithm of the product of these densities, at $y=(y_\xi)$, is $\sum_\xi w_\xi(\|y_\xi\|^2-2)/2$. Differentiating under the integral, which is justified as in the proof of Proposition~\ref{prop:invariant}, and using $\|X_\xi\|^2=2|a_\xi|^2$, we get
\[
\frac{d}{dt}\Psi(\mathbf 1+tw)\Big|_{t=0}=\sum_{\xi\in\Lambda_n^+}w_\xi\,\E\big[F(f_n)\big(|a_\xi|^2-1\big)\big]=\sum_{\xi\in\Lambda_n^+}w_\xi\,b_\xi .
\]
Hence
\begin{equation}\label{eq:torus-orth}
\sum_{\xi\in\Lambda_n^+}w_\xi\,b_\xi=0\qquad\text{for every $w$ satisfying~\eqref{eq:torus-w}.}
\end{equation}

\emph{Step 2: the coefficients are given by a quadratic form.} Let $\mathrm{Sym}_d$ be the space of real symmetric $d\times d$ matrices, with the scalar product $\langle A,B\rangle=\tr(AB)$, and let $T\colon\R^{\Lambda_n^+}\to\mathrm{Sym}_d$ be the linear map $T(w)=\sum_\xi w_\xi\,\xi\xi^\top$. Condition~\eqref{eq:torus-w} says that $w\in\ker T$, and~\eqref{eq:torus-orth} says that $b=(b_\xi)$ is orthogonal to $\ker T$. So $b$ lies in the image of the adjoint map, which is $T^*(B)=(\xi^\top B\xi)_{\xi\in\Lambda_n^+}$, because $\langle T(w),B\rangle=\sum_\xi w_\xi\,\xi^\top B\xi$. There is therefore $B\in\mathrm{Sym}_d$ such that
\begin{equation}\label{eq:torus-quadratic}
b_\xi=\xi^\top B\,\xi\qquad\text{for every }\xi\in\Lambda_n .
\end{equation}
Here we have put $b_{-\xi}=b_\xi$; the right-hand side is also even in $\xi$.

\emph{Step 3: symmetry.} Let $Q$ be a signed permutation matrix. The map $x\mapsto Qx$ is an isometry of $\T^d$, and $f_n(Qx)=N_n^{-1/2}\sum_\eta a_{Q\eta}e^{2\pi i\langle\eta,x\rangle}$. Thus $f_n\circ Q$ is the same function of the coefficients $a'_\eta=a_{Q\eta}$ as $f_n$ is of the $a_\eta$. Since $Q$ maps $\Lambda_n$ onto itself and commutes with $\xi\mapsto-\xi$, the families $(a'_\eta)$ and $(a_\eta)$ have the same law, and therefore the pairs $\big(f_n\circ Q,(a'_\eta)\big)$ and $\big(f_n,(a_\eta)\big)$ have the same law. Using also $F(f_n\circ Q)=F(f_n)$,
\[
b_{Q\eta}=\E\big[F(f_n)\big(|a_{Q\eta}|^2-1\big)\big]=\E\big[F(f_n\circ Q)\big(|a'_\eta|^2-1\big)\big]=\E\big[F(f_n)\big(|a_\eta|^2-1\big)\big]=b_\eta .
\]
Averaging~\eqref{eq:torus-quadratic} over the group of signed permutation matrices, we get $b_\xi=\xi^\top\bar B\xi$, where $\bar B$ is the average of $Q^\top BQ$. The matrix $\bar B$ commutes with every signed permutation matrix, so that $\bar B=\beta I_d$ by the fact recalled at the beginning of the proof, and $b_\xi=\beta\|\xi\|^2=\beta n$ for every $\xi$.

\emph{Step 4: the constant.} By~\eqref{eq:torus-blocks} and~\eqref{eq:h2-torus}, $\J F(f_n)=\beta n\,\frac{N_n}2\,h_2(f_n)$. To find the constant, multiply all the coefficients by $\sqrt s$, $s>0$. On the one hand, by the computation of Step~1 with $w=\mathbf 1$, $\frac{d}{ds}\Psi(s\mathbf 1)|_{s=1}=\sum_\xi b_\xi=\beta n\frac{N_n}2$. On the other hand, $\Psi(s\mathbf 1)=\E F(\sqrt s f_n)=m(u/\sqrt s)$, because $A_u(\sqrt s\phi)=A_{u/\sqrt s}(\phi)$, and $m$ is smooth, by~\eqref{eq:intro-gkf} applied to $f_n=f^0$; so the derivative is $-\frac u2m'(u)$. This proves~\eqref{eq:torus}.

Finally, $\Proj_1F(f_n)=\langle\E[F(f_n)X],X\rangle$ and, as in the proof of Theorem~\ref{thm:overview}, the vector $\E[F(f_n)X]$ is invariant under the translations. Its component in each plane $E_\xi$ is then invariant under all rotations of that plane, hence zero.
\end{proof}

\begin{proof}[Proof of Corollary~\ref{cor:torus}]
The field $f_n$ has variance one and gradient covariance $\frac{\lambda_n}dI_d$ (Step~1 with $t=0$), so that $g^{f_n}=\frac{\lambda_n}d\,g$. All the LKCs of the flat torus vanish except $\LKC_d(\T^d)=1$, and~\eqref{eq:intro-gkf} gives $m(u)=\flag d{d-k}(\lambda_n/d)^{(d-k)/2}\rho_{d-k}(u)$. Insert it in~\eqref{eq:torus}.
\end{proof}

\begin{remark}[Other lattices]
The proof uses the lattice $\mathbb Z^d$ only through its symmetries: Step~1 needs the gradient covariance of the field to be a multiple of the identity, and Step~3 needs the multiples of $\|x\|^2$ to be the only quadratic forms invariant under the symmetries. Both hold whenever the group of linear isometries preserving the lattice acts irreducibly on $\R^d$, as for the hexagonal lattice in the plane, and the proof applies to the corresponding flat tori, with $V$ in place of $1$.
\end{remark}

\begin{remark}[Critical points]\label{rem:critical-tori}
Step~1 is the only place where the functional matters: its mean must be the same for all the fields $f^t$, which have the variance and the gradient covariance of $f_n$ but different spectral measures. For the number of critical points of $f_n$ above a level this fails in general, because the mean depends also on the fourth spectral moments. If it is a differentiable function of the spectral moments of order two and four, the symmetries of $\Lambda_n$ give $b_\xi=\alpha+\beta\sum_i\xi_i^4$, and $\sum_i\xi_i^4$ is not constant on $\Lambda_n$. We have not computed $\beta$, and we see no reason for it to vanish. So on tori the second chaos of critical-point counts need not be a multiple of $h_2(f_n)$, while on spheres it is given by Corollary~\ref{cor:betti-critical}.
\end{remark}

\section*{Acknowledgements}
Domenico Marinucci is affiliated with INdAM (Istituto Nazionale di Alta Matematica ``Francesco Severi'') and GNAMPA. His research is supported by the PRIN project GRAFIA (CUP: E53D23005530006) and the MUR Departments of Excellence Programme 2023--2027, MatMod@Tov (CUP: E83C23000330006). Michele Stecconi is supported by the Luxembourg National Research Fund through the project Geometry and Fluctuations of Random Fields (grant O24/18972745/GFRF).

\end{document}